\documentclass[11pt,reqno]{amsart}

\usepackage{amsmath,amssymb,amsthm,mathrsfs,stmaryrd}
\usepackage{amscd}
\usepackage{graphicx}
\newcommand{\upinto}{\rotatebox[origin=c]{90}{$\hookrightarrow$}}
\usepackage[margin=1.15in]{geometry}
\usepackage{longtable}
\usepackage{tikz}
\tikzset{quiv/.style={>=stealth,inner sep=2pt,shorten >=1.5pt,shorten <=1pt,
  every label/.style={label distance=-2pt,font=\scriptsize}}}
\usepackage{hyperref}
\hypersetup{colorlinks=true,linkcolor=blue,citecolor=blue,urlcolor=blue}

\newtheorem{theorem}{Theorem}[section]
\newtheorem{proposition}[theorem]{Proposition}
\newtheorem{lemma}[theorem]{Lemma}
\newtheorem{corollary}[theorem]{Corollary}
\theoremstyle{definition}
\newtheorem{definition}[theorem]{Definition}
\newtheorem{remark}[theorem]{Remark}
\newtheorem{question}[theorem]{Question}
\newtheorem{example}[theorem]{Example}

\newtheorem{theoremA}{Theorem}

\DeclareMathOperator{\Gr}{Gr}

\DeclareMathOperator{\Res}{Res}
\DeclareMathOperator{\Rep}{Rep}
\DeclareMathOperator{\Nrd}{Nrd}
\DeclareMathOperator{\Proj}{Proj}
\DeclareMathOperator{\Sym}{Sym}
\DeclareMathOperator{\Aut}{Aut}
\DeclareMathOperator{\Hom}{Hom}

\DeclareMathOperator{\End}{End}
\DeclareMathOperator{\SB}{SB}
\DeclareMathOperator{\Br}{Br}
\DeclareMathOperator{\ind}{ind}
\DeclareMathOperator{\per}{per}

\DeclareMathOperator{\Mat}{Mat}
\DeclareMathOperator{\GL}{GL}

\DeclareMathOperator{\PGL}{PGL}

\DeclareMathOperator{\Spec}{Spec}

\DeclareMathOperator{\im}{im}
\newcommand{\bbP}{\mathbb{P}}
\newcommand{\bbA}{\mathbb{A}}
\newcommand{\bbZ}{\mathbb{Z}}
\newcommand{\bbN}{\mathbb{N}}
\newcommand{\bbC}{\mathbb{C}}
\newcommand{\bbG}{\mathbb{G}}
\newcommand{\Gm}{\bbG_m}
\newcommand{\kbar}{\overline{k}}
\newcommand{\ks}{k_{s}}
\newcommand{\Gal}{\Gamma_k}
\newcommand{\cM}{\mathcal{M}}
\newcommand{\cA}{\mathcal{A}}
\newcommand{\cS}{\mathcal{S}}
\newcommand{\cC}{\mathcal{C}}
\newcommand{\cL}{\mathcal{L}}
\newcommand{\cO}{\mathcal{O}}
\newcommand{\cI}{\mathcal{I}}
\newcommand{\cH}{\mathcal{H}}
\newcommand{\cU}{\mathcal{U}}
\newcommand{\cP}{\mathcal{P}}
\newcommand{\sA}{\mathscr{A}}
\newcommand{\Gbar}{\overline{G}}

\begin{document}

\title[Rationality of quiver moduli spaces, descents and Hurwitz spaces]
{Rationality of quiver moduli spaces,\\ their Galois descents and Hurwitz spaces}

\author{Jaya NN Iyer}

\address{The Institute of Mathematical Sciences, CIT Campus, Taramani, Chennai 600113, India}
\email{jniyer@imsc.res.in}

\address{Max-Planck-Institut f\"ur Mathematik, Vivatsgasse 7, 53111 Bonn, Germany}
\email{jniyer@mpim-bonn.mpg.de}

\date{\today}


\begin{abstract}
Let $k$ be an arbitrary field with separable closure $\ks$ and $\Gal=\Gal(\ks/k)$.  For a finite
quiver $Q$, a dimension vector $d$ and a stability parameter $\theta$, King's moduli space
$\cM^{\theta\text{-}ss}_{Q,d}$ of semistable representations acquires $k$-forms from two
independent sources: a Galois action permuting the vertices and arrows of $Q$, and a Galois twist
of the coefficients by a Brauer class, as studied by Hoskins and Schaffhauser.  We assemble both
into a single twisting group $\sA=\Gbar_{Q,d}\rtimes\Aut(Q,d,\theta)$ and prove that for
\emph{every} twist $c\in Z^1(\Gal,\sA(\ks))$ with nonempty semistable locus the $k$-form $M_c$ is
$k$-unirational.  We then bound the Brauer class of the generic $\Gbar_c$-torsor, and show that
$M_c$ is stably $k$-rational when that torsor is split.  Over the rational function field $k=t(x)$
the quiver twists become branched covers of $\bbP^1_t$, parametrised by a Hurwitz space, and
specialisation at a rational point of $\bbP^1_t$ recovers the forms of pure quiver type over $t$.
For the $n$-subspace quiver with $d=(m,\dots,m;r)$ the moduli space is the GIT quotient
$M(m,r,n)=\Gr(m,r)^n/\!\!/\PGL_r$ of configurations of points in $\bbP^{r-1}$, and for
$(m,r)=(1,2)$ the space $\overline{M}_{0,n}$ of Florence--Reichstein.
\end{abstract}

\maketitle

\setcounter{tocdepth}{1}
\tableofcontents

\section{Introduction}\label{sec:intro}

Let $k$ be a field with separable closure $\ks$ and absolute Galois group $\Gal$.  The motivating
example in this paper is the GIT quotient
\begin{equation}\label{eq:M0n}
M^{\mathrm{GIT}}_{0,n}\;=\;\bigl((\bbP^1)^n\bigr)^{ss}/\!\!/\PGL_2 ,
\end{equation}
taken with respect to the symmetric linearisation $\boxtimes_i\cO(1)$: the moduli of $n$ ordered
points on a line, birational to $\overline{M}_{0,n}$.  The symmetric group $S_n$ permutes the
factors, preserves the linearisation and centralises the diagonal $\PGL_2$.  Consequently a cocycle
in $H^1(k,S_n)$ --- equivalently a degree $n$ \'etale $k$-algebra $E$ --- twists the whole situation:
the parameter space becomes a Weil restriction $\Res_{E/k}\bbP^1_E$, the group stays split, and one
obtains a family of $k$-forms of \eqref{eq:M0n} indexed by $E$.

Beyond its role in moduli, the variety \eqref{eq:M0n} and the smooth compactification
$\overline{M}_{0,n}$ birational to it carry an arithmetic structure discovered by Goncharov and
Manin \cite{Go-Manin}: the pair $\bigl(\overline{M}_{0,n},\partial\overline{M}_{0,n}\bigr)$ is
defined over $\bbZ$, the relative cohomology along unions of boundary components is a mixed Tate
motive unramified over $\bbZ$, and with a suitable choice of frames the periods of the resulting
framed motives are exactly the multiple zeta values; the converse, that \emph{all} periods of
$M_{0,n}$ are multiple zeta values, was conjectured there and proved by Brown \cite{Br}.  The same
circle of ideas applied to $r$-planes rather than to points on a line gives the Grassmannian
polylogarithms of Gelfand--MacPherson \cite{GM} and Goncharov \cite{Go}: by the
Gelfand--MacPherson isomorphism the Grassmannian $r$-logarithm is a multivalued analytic function
on
\[
\Gr(r,2r)/\!\!/T\;\cong\;(\bbP^{r-1})^{2r}/\!\!/\PGL_r\;=\;M(1,r,2r)
\]
in the notation of \S\ref{sec:grass}, one of the spaces studied below, and it serves to express the
Borel regulator on $K_{2r-1}$.

In both constructions the field is fixed, and neither asks \emph{which} $k$-variety the
configuration space is.  Over a non-closed field it need not be the split one: the forms $M_E$
above are genuinely different $k$-varieties with the same geometry, twisting by $E$ replacing the
$n$ marked points by the points of $\Spec E$, that is by a Galois orbit.  The present paper is a
first step towards the arithmetic of that family.  The forms are classified by $H^1(k,\sA)$ for the
full twisting group $\sA=\Gbar_{Q,d}\rtimes\Aut(Q,d,\theta)$, whose quiver part becomes, for
$k=t(x)$, the set of branched covers of the line (\S\ref{sec:funcfield}), so that the twisting
datum is itself a geometric object; every form is $k$-unirational with Zariski dense $k$-points
(Theorem \ref{thmA}), which is what one needs before evaluating a function or specialising a
motive; and the class $[\cA_\alpha]$ of Theorem \ref{thmB} is the obstruction to a universal family
over the quotient, that is, to choosing the tautological configuration over $k$ rather than over
$\ks$.  We do not construct twisted polylogarithms or twisted $\zeta$-motives here, but provide the
birational and Brauer-theoretic ground for such a construction, in an index set --- \'etale
algebras $E$, or covers of $\bbP^1_t$ --- in which the Dedekind zeta function of $E$, rather than
of $k$, would be expected to appear.

Florence and Reichstein \cite{FR} determined the rationality of these forms: every one of them is
$k$-unirational; all of them are $k$-rational when $n$ is odd; and for $n$ even there exist forms
which are not even retract rational.  Hassett, Tschinkel and Zhang \cite{HTZ} isolated structured
even cases where rationality survives; and in
\cite{Iy2} the statements were transported to Kontsevich spaces of maps by means of an explicit $k$-model of M\"obius rational curves.
The parameter space $(\bbP^1)^n$ is rational, and
remains so after twisting, because $\Res_{E/k}\bbA^1_E\cong\bbA^n_k$ (Lemma
\ref{lem:weilres}(v)).  Second, the parity of $n$ which governs
\cite{FR} is the coprimality $\gcd(n,2)=1$, under which a
certain Brauer class vanishes.  Third, three $k$-rational markings normalised to $0,1,\infty$
rigidify $\PGL_2$ completely, and when enough split factors are present, gives rationality.

All three features belong to \textit{Quiver theory}.  Indeed
\eqref{eq:M0n} is a quiver moduli space: let $Q$ be the $n$-subspace quiver, with vertices
$1,\dots,n$ and a sink $0$, one arrow $i\to0$ for each $i$; let $d=(1,\dots,1;2)$ and let $\theta$ be
the symmetric stability parameter:
\[
\begin{tikzpicture}[quiv]
  \node (a1) at (0,1)   {$1$};
  \node (a2) at (1,1)   {$2$};
  \node (ad) at (2,1)   {$\cdots$};
  \node (an) at (3,1)   {$n$};
  \node (az) at (1.5,0) {$0$};
  \draw[->] (a1) -- (az);
  \draw[->] (a2) -- (az);
  \draw[->] (an) -- (az);
\end{tikzpicture}
\]
Then a representation of $Q$ is a tuple of linear maps
$k\to k^2$, generically $n$ points of $\bbP^1$, King's semistability criterion \cite{Ki} is the classical
condition $\#\{i:x_i=p\}\le n/2$, and
\[
\cM^{\theta\text{-}ss}_{Q,d}\;\cong\;M^{\mathrm{GIT}}_{0,n}.
\]
Replacing $d=(1,\dots,1;2)$ by $(m,\dots,m;r)$ replaces $\bbP^1$ by the Grassmannian $\Gr(m,r)$ and
$\PGL_2$ by $\PGL_r$. The $S_n$-action which produced the forms is a special case of
$\Aut(Q,d,\theta)$, the automorphisms of the quiver preserving $d$ and $\theta$.

The second source of $k$-forms is due to Hoskins and Schaffhauser
\cite{HS}, who study the $k$-rational points of $\cM^{\theta\text{-}ss}_{Q,d}$ over a perfect field: the moduli of twisted representations are $k$-forms of
$\cM^{\theta\text{-}gs}_{Q,d,\ks}$ \cite[Thm.~1.3]{HS} and exhibit the Brauer class obstructing a
universal family, together with a twisted universal family.  In the language below, these
are exactly the twists with \textit{trivial quiver part} (see \S\ref{no-quiver}).

We now state our main theorems.
Throughout, $Q=(V,A,h,t)$ is a finite quiver, $d\in\bbN^V$, $\theta\in\bbZ^V$, and
\[
\Rep_{Q,d}=\bigoplus_{a\in A}\Mat_{d_{h(a)}\times d_{t(a)}},\qquad
G_{Q,d}=\prod_{v\in V}\GL_{d_v},\qquad \Gbar_{Q,d}=G_{Q,d}/\Delta,
\]
with $\Delta\cong\Gm$ the central scalars, which act trivially; see \S\ref{sub:quivers}.  We write
$N=\dim\Rep_{Q,d}$ and $N'=\sum_vd_v^2=\dim G_{Q,d}$.  The twisting group is
\[
\sA\;=\;\Gbar_{Q,d}\rtimes\Aut(Q,d,\theta)
\]
of Definition \ref{def:twistgroup}; a cocycle $c\in Z^1(\Gal,\sA(\ks))$ twists the quiver, the
coefficients, or both.

The twisted objects $\Rep_c$, $G_c$ and $\Gbar_c$ occurring below are obtained from $c$ by Galois
descent, as follows (\S\ref{sub:descent}).  The cocycle makes $\Gal$ act on $\Rep_{Q,d}(\ks)$ and on
$G_{Q,d}(\ks)$ by the twisted semilinear rules
\[
\tau\ast_cM\;=\;c_\tau\cdot\tau(M),\qquad\qquad
\tau\ast_cg\;=\;c_\tau\,\tau(g)\,c_\tau^{-1},
\]
the first by the given action of $\sA$ on the representation space and the second by its action on
$G_{Q,d}$ --- the $\Gbar$-component acting by conjugation and the $\Aut(Q,d,\theta)$-component by
permuting the factors $\GL_{d_v}$.  Both descent data are effective, so we obtain
\[
\Rep_c,\qquad G_c,\qquad \Gbar_c\;:=\;G_c/\Delta :
\]
here $\Rep_c$ is a $k$-form of the affine space $\Rep_{Q,d}$, and $G_c$ is a $k$-form of the
reductive group $G_{Q,d}$, acting on $\Rep_c$ by $k$-morphisms.  Since $\sA$ fixes the central
scalars pointwise, the subgroup $\Delta\cong\Gm$ remains central
in $G_c$; the quotient $\Gbar_c=G_c/\Delta$ is therefore defined, and is a $k$-form of
$\Gbar_{Q,d}$.  The GIT quotient is formed with respect to $\Gbar_c$ which acts faithfully, and freely on the geometrically stable locus --- so that the
generic torsor of Theorem \ref{thmB} below is a $\Gbar_c$-torsor. 

Explicitly, let $O_1,\dots,O_\nu$ be the orbits of $\Gal$ acting on the vertex set $V$ through the
$\Aut(Q,d,\theta)$-component of $c$, let $E_j$ be the \'etale $k$-algebra of $O_j$ --- a field,
separable over $k$ of degree $e_j=|O_j|$ --- and let $d_{O_j}:=d_v$ for $v\in O_j$, the dimension
vector being constant along each orbit.  In these terms,
\begin{equation}\label{eq:Gcintro}
G_c\;=\;\prod_{j=1}^{\nu}\Res_{E_j/k}\GL_1(\cA_j),
\end{equation}
a product of Weil restrictions of unit groups of central simple $E_j$-algebras $\cA_j$ of degree
$d_{O_j}$ determined by $c$; when $c$ twists only the quiver and not the coefficients --- a
\emph{pure quiver twist} --- each $\cA_j$ is split and \eqref{eq:Gcintro} reads
$G_c=\prod_j\Res_{E_j/k}\GL_{d_{O_j},E_j}$.  Finally
\[
M_c\;=\;\Rep_c/\!\!/_{\chi_\theta}G_c
\]
is a $k$-form of $\cM^{\theta\text{-}ss}_{Q,d}$, and $M^{gs}_c=\Rep^{s}_c/G_c$ a $k$-form of
$\cM^{\theta\text{-}gs}_{Q,d}$ (Lemma \ref{lem:qforms}).  

The first main theorem is:

\begin{theoremA}[Theorem \ref{thm:quiverunirat}]\label{thmA}
Let $(Q,d,\theta)$ be arbitrary over an arbitrary field $k$ and let
$c\in Z^1(\Gal,\sA(\ks))$ be any twist.  Then:
\begin{enumerate}
\item[(i)] if the semistable locus is nonempty over $\ks$ then \emph{every} $k$-form $M_c$ of the
moduli space is $k$-unirational;
\item[(ii)] if moreover $k$ is infinite, then $M_c(k)$ is Zariski dense in $M_c$; in particular
$M_c(k)\ne\emptyset$.
\end{enumerate}
\end{theoremA}

The second theorem computes the obstruction.  Assume the stable locus
is nonempty and $\Gbar_c$ acts generically freely on it, so that $\Rep_c\dashrightarrow M^{gs}_c$ is
generically a $\Gbar_c$-torsor over $K=k(M_c)$, of class $\alpha\in H^1(K,\Gbar_c)$, and let
$[\cA_\alpha]\in\Br(K)$ be the image of $\alpha$ under $H^1(K,\Gbar_c)\to H^2(K,\Delta)=\Br(K)$.

\begin{theoremA}[Proposition \ref{prop:quiverindex}, Proposition \ref{prop:quiverstable}]\label{thmB} The following holds.
\begin{enumerate}
\item[(i)] the Brauer class of the generic torsor is bounded by
\[
\per\,[\cA_\alpha]\ \Big|\ \gcd\bigl(e_1d_{O_1},\ \dots,\ e_\nu d_{O_\nu}\bigr)=:g,
\]
and by the index in place of the period, $\ind\,[\cA_\alpha]\mid g$, when $c$ is a pure quiver
twist;
\item[(ii)] if that gcd equals $1$, then $M_c$ is stably $k$-rational, that is,
\[
k(M_c)\bigl(t_1,\dots,t_{N'-1}\bigr)\;\cong\;k(x_1,\dots,x_{N});
\]
(indeed $\alpha=0$, so that the generic torsor has a rational section).
\end{enumerate}
\end{theoremA}

For a twist with trivial quiver part all $e_j=1$ and (i) reads
$\per\mid\gcd_vd_v$, recovering at the generic point the divisibility of \cite[Prop.~3.14]{HS} up
to the index/period distinction; the non-existence of a universal family for non-primitive $d$
\cite{RS} is the statement $\alpha\ne0$.

Both theorems have twist $c$ with class $\alpha$.  These become explicit over $k=t(x)$, the
function field of $\bbP^1_t$, where a twist splits into a quiver part and an inner part
(Proposition \ref{prop:twistsplit}): the quiver part is a branched $\Gamma$-cover of $\bbP^1_t$,
and the inner part a Brauer class of $t(x)$, described by Faddeev's sequence through its constant
part in $\Br(t)$ and its residues on the line.  The unirationality of Theorem \ref{thmA} then
acquires a geometric reading: the rational sections of a model of $M_c$ over $\bbP^1_t$ are Zariski
dense (Corollary \ref{cor:ffsections}).  Section \ref{sec:hurwitz} turns to the parameters
themselves, the quiver twists with prescribed branch data being parametrised by a Hurwitz space
whose points are the covers and whose connected components are the braid orbits on Nielsen classes \cite{FV}.
We explore whether a single space can carry the inner twists as well.  Composing the Hurwitz
parametrisation with specialisation at a $t$-rational point of $\bbP^1_t$ recovers every form over
$t$ of pure quiver type (Proposition \ref{prop:hurwitzspec}); the parametrisation by the Hurwitz
space itself is subject to the field of moduli of a cover being a field of definition
(\S\ref{sub:hurwitzfamily}).

This paper is organised as follows.  Sections
\ref{sec:prelim}--\ref{sec:main} work with an arbitrary finite quiver, an arbitrary dimension vector
and an arbitrary stability parameter over an arbitrary field. We treat simultaneously the two
sources of $k$-forms: the vertex-and-arrow twists just described, and the coefficient twists by a
Brauer class \cite{HS}.  Section \ref{sec:grass} then
specialises to products of Grassmannians.  Section \ref{sec:funcfield} takes $k=t(x)$, where the
picture becomes geometric: twists are branched covers of $\bbP^1_t$.  Section \ref{sec:hurwitz} observes that the quiver twists over
$t(x)$ are parametrised by a Hurwitz space, and asks for a parameter space carrying the inner twists
as well.  Appendix \ref{sec:appendix} contains the Weil restriction and Galois
descent in coordinates.

\textbf{Acknowledgements:} We thank Matthias Wendt for directing us towards works by Goncharov-Manin \cite{Go-Manin} and its relationship with Borel regulators, which we studied in \cite{Iy-Si}. This paper is a sequel to \cite{Iy2}, and we thank the Max-Planck-Instit\"ut for Mathematik, Bonn for their hospitality  and support during 2025-2027. 

AI Disclosure: Claude AI was used in formatting/organizing the article, drawing the figures, and for proof checking.

\section{Preliminaries}\label{sec:prelim}

\subsection{Notation and conventions}\label{sub:notation}
The following notation is fixed throughout.

\begin{longtable}{@{}p{0.215\textwidth}p{0.715\textwidth}@{}}
\multicolumn{2}{@{}l@{}}{\emph{Fields and Galois cohomology}}\\*[3pt]
$k$ & an arbitrary field: no hypothesis on characteristic or cardinality is made unless stated, and
statements about density of $k$-points assume $k$ infinite\\[2pt]
$\ks$, $\kbar$ & a separable, respectively algebraic, closure of $k$\\[2pt]
$\Gal$ & the absolute Galois group $\Gal=\mathrm{Gal}(\ks/k)$, a profinite group\\[2pt]
$H^i(k,G)$, $Z^1(\Gal,G(\ks))$ & continuous Galois cohomology $H^i\bigl(\Gal,G(\ks)\bigr)$ and
continuous $1$-cocycles; all cocycles are continuous\\[2pt]
$L/k$, $F/k$ & field extensions; $L_1,\dots,L_s$ are the field factors of an \'etale algebra\\[2pt]
$K$ & reserved for the function field $k(M_c)$ of a moduli space (\S\ref{sub:brauerclass})\\[2pt]
$t$, $x$ & in \S\ref{sec:funcfield} only, the base field and the variable of $k=t(x)$\\[6pt]
\multicolumn{2}{@{}l@{}}{\emph{\'Etale algebras}}\\*[3pt]
$E$ & a \emph{degree $n$ \'etale $k$-algebra}: equivalently a $\Gal$-set of cardinality $n$,
equivalently a class in $H^1(k,S_n)$\\[2pt]
$d_i$, $\delta$ & $d_i=[L_i:k]$ for the field factors of $E$, so $\sum_id_i=n$; and
$\delta=\gcd_id_i$\\[2pt]
$E_j$, $e_j$, $O_j$, $\nu$ & the \'etale algebra, its degree $e_j=|O_j|$, and the $\Gal$-orbit of
vertices it corresponds to; $\nu$ is the number of orbits (Theorem \ref{thmB})\\[2pt]
$\Res_{E/k}$ & Weil restriction along $E/k$ (\S\ref{sub:weilrestriction})\\[6pt]
\multicolumn{2}{@{}l@{}}{\emph{Quivers and their moduli}}\\*[3pt]
$Q=(V,A,h,t)$ & a finite quiver: vertices $V$, arrows $A$, head and tail maps (\S\ref{sub:quivers})\\[2pt]
$A_{vw}$, $m_{vw}$ & the arrows from $v$ to $w$, and their number\\[2pt]
$d\in\bbN^V$, $\theta\in\bbZ^V$ & dimension vector and stability parameter; $\theta'$ is the
normalisation \eqref{eq:character} and $\mu_\theta$ the slope \eqref{eq:slope}\\[2pt]
$\Rep_{Q,d}$, $N$ & the representation space \eqref{eq:repspace} and its dimension
$N=\sum_{v,w}m_{vw}d_vd_w$\\[2pt]
$G_{Q,d}$, $N'$ & $\prod_v\GL_{d_v}$ and its dimension $N'=\sum_vd_v^2$ \eqref{eq:repgroup}\\[2pt]
$\Delta$, $\Gbar_{Q,d}$ & the central scalars $\cong\Gm$, which act trivially, and the quotient
$G_{Q,d}/\Delta$, which acts faithfully; \emph{not} $\prod_v\PGL_{d_v}$ (\emph{(G2)} of
\S\ref{sub:groups})\\[2pt]
$\chi_\theta$ & the linearising character \eqref{eq:character}\\[2pt]
$\cM^{\theta\text{-}ss}_{Q,d}$, $\cM^{\theta\text{-}gs}_{Q,d}$ & King's moduli spaces of semistable,
respectively geometrically stable, representations \eqref{eq:quivermoduli}\\[2pt]
$\Aut(Q,d,\theta)$, $\Sigma$, $\Gamma$ & the automorphisms of $Q$ preserving $d$ and $\theta$, its
vertex part $\Sigma(Q,d,\theta)$ (\S\ref{rem:autstructure}), and the abbreviation
$\Gamma=\Aut(Q,d,\theta)$ of \S\ref{sub:ffsplit}\\[2pt]
$\sA$ & the twisting group $\Gbar_{Q,d}\rtimes\Aut(Q,d,\theta)$ (Definition
\ref{def:twistgroup})\\[2pt]
$c$, $\rho$, $\beta$ & a twist $c\in Z^1(\Gal,\sA(\ks))$, its quiver part $\rho$ and its inner part
$\beta$ (Proposition \ref{prop:twistsplit})\\[2pt]
$\Rep_c$, $G_c$, $\Gbar_c$ & the descended space and groups (\S\ref{sub:descent}); $c$ is a
\emph{pure quiver twist} when its $\Gbar$-component is trivial\\[2pt]
$M_c$, $M^{gs}_c$ & the $k$-forms $\Rep_c/\!\!/_{\chi_\theta}G_c$ and $\Rep^{s}_c/G_c$
\eqref{eq:twistedmoduli}\\[2pt]
$\alpha$, $[\cA_\alpha]$, $\delta_c$ & the class of the generic $\Gbar_c$-torsor, its Brauer class,
and the connecting map of \eqref{eq:centralext}\\[2pt]
$(\star)$ & the standing hypothesis of Definition \ref{def:starq}\\[6pt]
\multicolumn{2}{@{}l@{}}{\emph{Grassmannians and the specialisations}}\\*[3pt]
$\Gr(m,r)$ & the Grassmannian of $m$-planes in $k^r$\\[2pt]
$X$, $L$, $M(m,r,n)$ & $X=\Gr(m,r)^n$ with the symmetric Pl\"ucker linearisation
$L=\boxtimes_i\cO_{\Gr}(1)$, and $M(m,r,n)=X^{ss}/\!\!/\PGL_r$ \eqref{eq:Xdef}\\[2pt]
$X_E$, $M_E$ & the twisted parameter space $\Res_{E/k}\Gr(m,r)_E$ and its quotient (Proposition
\ref{prop:weil})\\[2pt]
$p$ & the integer $r/m$, when $m\mid r$\\[2pt]
$M^{\mathrm{GIT}}_{0,n}$ & the motivating quotient \eqref{eq:M0n}\\[6pt]
\multicolumn{2}{@{}l@{}}{\emph{Central simple algebras}}\\*[3pt]
$\Br(K)$, $\ind(A)$, $\per(A)$ & the Brauer group, and the index and period of a central simple
$K$-algebra $A$\\[2pt]
$\SB_m(A)$ & the generalised Severi--Brauer variety of right ideals of $A$ of reduced dimension
$m$\\[2pt]
$\Nrd$ & the reduced norm\\
\end{longtable}

\smallskip
  A \emph{variety} over $k$ is a reduced separated
$k$-scheme of finite type; all those occurring below are irreducible.  All quotients written
$/\!\!/$ are GIT quotients with respect to the indicated linearisation, and $\sim_k$ denotes
birational equivalence over $k$.  An action of a group scheme $G$ on a variety $Y$ is
\emph{generically free} if the stabiliser of a point of some dense open subscheme of $Y_{\ks}$ is
trivial; for the quotients below the relevant statement is that the stabiliser of a geometrically
stable point is the central $\Delta$ (Lemma \ref{lem:stabdelta}).  Finally, for central simple
algebras we use freely that $\SB_m(A)(L)\ne\emptyset$ if and only if $\ind(A_L)\mid m$
\cite[\S1.C, \S26]{KMRT}, and that
\begin{equation}\label{eq:indexrestr}
\ind(A)\ \big|\ [L:K]\cdot\ind(A_L)
\end{equation}
for a finite field extension $L/K$ \cite[Prop.~4.5.8]{GS}.

\subsection{$k$-forms}\label{sub:kforms}

\begin{definition}[$k$-forms]\label{def:kform}
Let $Y$ be a quasi-projective $k$-variety.  A \emph{$k$-form} of $Y$ is a quasi-projective
$k$-variety $Y'$ together with an isomorphism $Y'\times_k\ks\cong Y\times_k\ks$ of $\ks$-varieties;
two forms are regarded as the same if they are isomorphic over $k$, and the set of forms is pointed
by $Y$ itself.  The same definition is used for an object carrying structure, the isomorphism being
required to respect it: for a \emph{pair} $(Y,G)$ consisting of a variety and an action of a
$k$-group $G$ on it; for a \emph{linearised pair} $(Y,G,L)$; and for a $k$-group, a $k$-algebra or a
$k$-vector space. 
\end{definition}

The standard classification \cite[\S2.3]{GS}, \cite[Ch.~III, \S1]{Se2} is that the pointed set of
$k$-forms of $Y$ is in natural bijection with $H^1\bigl(k,\Aut(Y_{\ks})\bigr)$, a cocycle $c$ being
sent to the variety obtained by descending $Y_{\ks}$ along the semilinear action twisted by $c$; the
base point corresponds to the trivial class.

\begin{enumerate}
\item[(F1)] For the triple $(\Rep_{Q,d},G_{Q,d},\chi_\theta)$ the relevant automorphisms are the
twisting group $\sA=\Gbar_{Q,d}\rtimes\Aut(Q,d,\theta)$ of Definition \ref{def:twistgroup}, and a
class in $H^1(k,\sA)$ produces simultaneously the forms $\Rep_c$, $G_c$ and $M_c$ (Lemma
\ref{lem:qforms}).  
\item[(F2)] For the pair $\bigl(\Gr(m,r)^n,\PGL_r^{\Delta}\bigr)$ the automorphism group is computed
in Lemma \ref{lem:normalizer}; its $S_n$-part gives the forms $X_E$ of Proposition \ref{prop:weil},
and its $\PGL_r$-part the Severi--Brauer forms $\Res_{E/k}\SB_m(A_0\otimes_kE)$ attached to a
central simple $k$-algebra $A_0$ of degree $r$.
\end{enumerate}

\subsection{Quivers, representations and moduli}\label{sub:quivers}
A \emph{quiver} $Q=(V,A,h,t)$ is a finite oriented multigraph: finite sets $V$ of vertices and $A$
of arrows together with head and tail maps $h,t:A\to V$.  We write $A_{vw}=\{a\in A: t(a)=v,\
h(a)=w\}$ and $m_{vw}=\#A_{vw}$.  A \emph{representation} of $Q$ in $k$-vector spaces is a tuple
$\bigl((W_v)_{v\in V},(\varphi_a)_{a\in A}\bigr)$ with $\varphi_a:W_{t(a)}\to W_{h(a)}$ linear, and
its \emph{dimension vector} is $(\dim_kW_v)_v$.

Fix $d\in\bbN^{V}$.  Every $d$-dimensional representation is a point of the affine space
\begin{equation}\label{eq:repspace}
\Rep_{Q,d}\;:=\;\bigoplus_{a\in A}\Mat_{d_{h(a)}\times d_{t(a)}},\qquad
N\;:=\;\dim\Rep_{Q,d}\;=\;\sum_{a\in A}d_{h(a)}d_{t(a)}\;=\;\sum_{v,w\in V}m_{vw}\,d_vd_w,
\end{equation}
on which the reductive $k$-group
\begin{equation}\label{eq:repgroup}
G_{Q,d}\;:=\;\prod_{v\in V}\GL_{d_v},\qquad N'\;:=\;\dim G_{Q,d}\;=\;\sum_{v\in V}d_v^{2},
\end{equation}
acts by $g\cdot M=\bigl(g_{h(a)}M_ag_{t(a)}^{-1}\bigr)_{a\in A}$, the orbits being the isomorphism
classes.  The subgroup of scalars
\[
\Delta\;:=\;\bigl\{(\lambda I_{d_v})_{v\in V}\ :\ \lambda\in\Gm\bigr\}\;\cong\;\Gm
\]
is central in $G_{Q,d}$ and acts trivially on $\Rep_{Q,d}$; we set $\Gbar_{Q,d}:=G_{Q,d}/\Delta$,
which is the group that acts faithfully in the cases of interest.

A \emph{stability parameter} is $\theta\in\bbZ^{V}$.  It defines the slope of a nonzero
representation $W$,
\begin{equation}\label{eq:slope}
\mu_\theta(W)\;:=\;\frac{\sum_{v}\theta_v\dim W_v}{\sum_v\dim W_v}\;\in\;\mathbb Q,
\end{equation}
and $W$ is \emph{$\theta$-semistable} if $\mu_\theta(W')\le\mu_\theta(W)$ for every nonzero
subrepresentation $W'\subseteq W$, \emph{$\theta$-stable} if the inequality is strict for every
proper nonzero $W'$, and \emph{$\theta$-polystable} if it is a direct sum of $\theta$-stable
representations of equal slope.  For a fixed slope $\mu$ the $\theta$-semistable representations
form an abelian, noetherian and artinian full subcategory of all representations, whose simple
(resp.\ semisimple) objects are the stable (resp.\ polystable) ones; in particular the category is
closed under direct sums and extensions, and a direct sum of two nonzero semistable representations
of the same slope is semistable but not stable.  

GIT enters through the character
\begin{equation}\label{eq:character}
\chi_\theta\bigl((g_v)_v\bigr)\;=\;\prod_{v\in V}(\det g_v)^{-\theta'_v},\qquad
\theta'_v:=\theta_v\textstyle\sum_{w}d_w-\sum_w\theta_wd_w,
\end{equation}
which is trivial on $\Delta$ because $\sum_v\theta'_vd_v=0$, so that it linearises the action on
$\Rep_{Q,d}\times\bbA^1$.  Mumford's GIT in Seshadri's form yields over any field the quotients
\begin{equation}\label{eq:quivermoduli}
\cM^{\theta\text{-}ss}_{Q,d}\;:=\;\Rep_{Q,d}/\!\!/_{\chi_\theta}G_{Q,d}
\;=\;\Proj\bigoplus_{n\ge0}H^0\bigl(\Rep_{Q,d},\cL_\theta^{\,n}\bigr)^{G_{Q,d}},
\qquad
\cM^{\theta\text{-}gs}_{Q,d}\;:=\;\Rep^{\chi_\theta\text{-}s}_{Q,d}/G_{Q,d},
\end{equation}
the first a coarse moduli space for $\theta$-semistable families up to $S$-equivalence, the second an
open subvariety which is a coarse moduli space for the geometrically stable ones; see \cite{Ki} over
an algebraically closed field and \cite[\S2]{HS} in general.

\begin{proposition}[King's criterion]\label{prop:king}
Let $M\in\Rep_{Q,d}$.  Then $M$ is $\chi_\theta$-semistable in the sense of GIT if and only if the
corresponding representation is $\theta$-semistable, and $\chi_\theta$-stable if and only if it is
$\theta$-geometrically stable.
\end{proposition}

\begin{proof}
\cite[Prop.~3.1]{Ki} over an algebraically closed field; the general case follows because GIT
(semi)stability commutes with base field extension \cite[Prop.~2.11]{HS}.
\end{proof}

Explicitly, a point $M\in\Rep_{Q,d}$ is the tuple $(M_a)_{a\in A}$ of linear maps
$M_a:\ks^{d_{t(a)}}\to\ks^{d_{h(a)}}$ between the fixed spaces $\ks^{d_v}$, and a
\emph{subrepresentation} of $M$ is a tuple $U=(U_v)_{v\in V}$ of subspaces $U_v\subseteq\ks^{d_v}$
which $M$ preserves,
\[
M_a\bigl(U_{t(a)}\bigr)\;\subseteq\;U_{h(a)}\qquad\text{for every }a\in A ;
\]
it is \emph{proper nonzero} when $U\ne0$ and $U\ne(\ks^{d_v})_v$.  In these terms $M$ is semistable
if and only if
\begin{equation}\label{eq:kingineq}
\sum_{v\in V}\theta'_v\dim U_v\;\le\;0
\end{equation}
for every subrepresentation $U$ of $M$, and stable if and only if the inequality is strict for every
proper nonzero one.  Since the $U_v$ are taken over $\ks$, this is a condition on $M_{\ks}$, which is
why the second half of Proposition \ref{prop:king} pairs $\chi_\theta$-stability with
\emph{geometric} stability.  The inequality \eqref{eq:kingineq} is the slope inequality
$\mu_\theta(U)\le\mu_\theta(M)$ of \eqref{eq:slope} rewritten with the normalised weights $\theta'_v$
of \eqref{eq:character}, which is what makes $\chi_\theta$ the right linearisation.

\subsection{Groups and torsors}\label{sub:groups}

\begin{enumerate}
\item[(G1)] $G_{Q,d}=\prod_{v\in V}\GL_{d_v}$ of \eqref{eq:repgroup} is the group that acts on
$\Rep_{Q,d}$, with orbits the isomorphism classes.  It does \emph{not} act faithfully: the central
subgroup $\Delta\cong\Gm$ of scalars acts trivially.  It is the group with respect to which the GIT
quotient \eqref{eq:quivermoduli} is formed, and the character $\chi_\theta$ of
\eqref{eq:character} is a character of $G_{Q,d}$ trivial on $\Delta$.
\item[(G2)] $\Gbar_{Q,d}=G_{Q,d}/\Delta$ is the group that acts faithfully, and by Lemma
\ref{lem:stabdelta} below freely on the geometrically stable locus.  There are projections
\begin{equation}\label{eq:projv}
\mathrm{pr}_v:\ \Gbar_{Q,d}\longrightarrow\PGL_{d_v}\qquad(v\in V),
\end{equation}
induced by $G_{Q,d}\to\GL_{d_v}$, and it is through these that the Brauer class will be computed.
Every torsor called \emph{generic} below --- in \S\ref{sub:brauerclass} and its specialisations ---
is a $\Gbar$-torsor.
\end{enumerate}

\subsection{Geometric stability}\label{sub:geomstab}
Over a non-closed field one must distinguish stability from geometric stability. Semistability is independent of base field extension: if $L/k$ is
any field extension, $W$ is $\theta$-semistable if and only if $L\otimes_kW$ is.  Stability is not:
for $k=\mathbb R$, $L=\bbC$ a stable $\mathbb R$-representation may become merely polystable,
$\bbC\otimes W\cong U\oplus\tau(U)$.  One therefore calls $W$ \emph{$\theta$-geometrically stable}
if $L\otimes_kW$ is $\theta$-stable for every extension $L/k$; equivalently, if
$\ks\otimes_kW$ is $\theta$-stable.  

\begin{lemma}[{\cite[Cor.~2.14]{HS}}]\label{lem:stabdelta}
For $M\in\Rep^{\theta\text{-}gs}_{Q,d}$ the stabiliser of $M$ in $G_{Q,d}$ is exactly
$\Delta_{\kappa(M)}$.  Equivalently, $\Gbar_{Q,d}$ acts freely on the geometrically stable locus.
\end{lemma}

\begin{definition}\label{def:starq}
For a triple $(Q,d,\theta)$ we write
\[
(\star)\qquad \Rep^{\theta\text{-}gs}_{Q,d,\ks}\ne\emptyset ,
\]
and we say that $(\star)$ \emph{holds} when the geometrically stable locus is nonempty over
$\ks$.  By Lemma \ref{lem:qforms} below this is a condition on $(Q,d,\theta)$.  Under $(\star)$ the quotient $\cM^{\theta\text{-}gs}_{Q,d}$ is a
geometric quotient, $k(\cM^{\theta\text{-}gs}_{Q,d})=k(\Rep_{Q,d})^{G_{Q,d}}$, and by Lemma
\ref{lem:stabdelta} the map $\Rep^{s}\dashrightarrow\cM^{gs}$ is generically a
$\Gbar_{Q,d}$-torsor.
\end{definition}

\begin{example}[$n$ points on $\bbP^1$]\label{ex:P1n}
Let $Q$ be the \emph{$n$-subspace quiver}: $V=\{0,1,\dots,n\}$, one arrow $i\to0$ for each
$1\le i\le n$.  Take $d=(d_1,\dots,d_n;d_0)=(1,\dots,1;2)$ and the symmetric
stability parameter $\theta=(2,\dots,2;-n)$, so that $\theta'$ is proportional to the same vector.
The following is the quiver diagram:
\[
\begin{tikzpicture}[quiv]
  \node[label=above:{$(1)$}] (a1) at (0,1.1)   {$1$};
  \node[label=above:{$(1)$}] (a2) at (1.1,1.1) {$2$};
  \node                      (ad) at (2.2,1.1) {$\cdots$};
  \node[label=above:{$(1)$}] (an) at (3.3,1.1) {$n$};
  \node[label=below:{$(2)$}] (az) at (1.65,0)  {$0$};
  \draw[->] (a1) -- (az);
  \draw[->] (a2) -- (az);
  \draw[->] (an) -- (az);
\end{tikzpicture}
\]
Then:
\begin{enumerate}
\item[(i)] $\Rep_{Q,d}=\Hom(k,k^2)^{\oplus n}=(k^2)^{\oplus n}$, of dimension $N=2n$, and
$G_{Q,d}=\Gm^n\times\GL_2$ of dimension $N'=n+4$.
\item[(ii)] On the open locus where every $\varphi_i\ne0$, the quotient by $\Gm^n$ is
$(\bbP^1)^n$, and the residual action of $\GL_2$ is through $\PGL_2$; write $x_i:=[\varphi_i(1)]$
for the resulting configuration of points of $\bbP^1$.  A subrepresentation of
$M=(\varphi_1,\dots,\varphi_n)$ is a subspace $U_0\subseteq k^2$ together with subspaces
$U_i\subseteq k$ satisfying $\varphi_i(U_i)\subseteq U_0$.  Here $\theta'$ is the normalised weight
vector of \eqref{eq:character}: one has $\sum_vd_v=n+2$ and $\sum_v\theta_vd_v=2n-2n=0$, so
\[
\theta'_i\;=\;2(n+2)\quad(1\le i\le n),\qquad \theta'_0\;=\;-n(n+2),
\]
that is, $\theta'=(n+2)\cdot(2,\dots,2;-n)$.  The left-hand side of \eqref{eq:kingineq} is therefore,
up to the positive factor $n+2$,
\[
2\,\#\{i:U_i=k\}\;-\;n\dim U_0 .
\]
If $U_0=0$ then every $U_i=0$, as all $\varphi_i\ne0$; if $U_0=k^2$ the expression is at most
$2n-2n=0$.  So the only constraints come from $\dim U_0=1$, that is from a point $p\in\bbP^1$, and
there the largest admissible choice is $U_i=k$ for exactly those $i$ with $x_i=p$.  Thus
\eqref{eq:kingineq} reads $2\,\#\{i:x_i=p\}\le n$, and we recover the classical criterion: the
configuration is semistable if and only if $\#\{i:x_i=p\}\le n/2$ for every $p$, and stable if and
only if all these inequalities are strict.
\item[(iii)] Consequently $\cM^{\theta\text{-}ss}_{Q,d}\cong M^{\mathrm{GIT}}_{0,n}$ of
\eqref{eq:M0n}, and $X^{s}=X^{ss}$ exactly when $n$ is odd.  The hypothesis $(\star)$ holds
if and only if $n\ge3$.
\end{enumerate}
\end{example}

\section{Twisted quiver data and their $k$-forms}\label{sec:twist}

\subsection{The twisting group}\label{sub:twistgroup}

\begin{definition}\label{def:twistgroup}
Let $\Aut(Q,d,\theta)$ be the group of automorphisms $\varphi=(\varphi_V,\varphi_A)$ of $Q$ --- pairs
of bijections of $V$ and of $A$ with $h\varphi_A=\varphi_Vh$ and $t\varphi_A=\varphi_Vt$ ---
satisfying
\[
d\circ\varphi_V=d,\qquad \theta\circ\varphi_V=\theta .
\]
It is a finite constant $k$-group scheme.  It permutes the summands of \eqref{eq:repspace} and the
factors of \eqref{eq:repgroup} compatibly, the relevant matrix blocks having equal size by
$\varphi$-invariance of $d$; it fixes $\Delta$ pointwise; and it preserves the character
\eqref{eq:character}, by $\varphi$-invariance of $\theta$.  Set
\[
\sA\;:=\;\Gbar_{Q,d}\rtimes\Aut(Q,d,\theta),
\]
a linear algebraic $k$-group acting on $\Rep_{Q,d}$ by $k$-linear automorphisms and on $G_{Q,d}$ by
group automorphisms, compatibly in the sense of \eqref{eq:compat} below.  A \emph{twist} of
$(Q,d,\theta)$ is a continuous cocycle $c\in Z^1(\Gal,\sA(\ks))$.
\end{definition}

\subsection{The structure of $\Aut(Q,d,\theta)$}\label{rem:autstructure}
	\leavevmode
	\begin{enumerate}
		\item[(i)] \emph{(The exact sequence.)}  An automorphism carries $A_{vw}$ bijectively onto
		$A_{\varphi_V(v)\varphi_V(w)}$, so restriction to vertices gives
		\[
		1\longrightarrow\prod_{(v,w)\in V\times V}S_{m_{vw}}\longrightarrow\Aut(Q,d,\theta)
		\longrightarrow\Sigma(Q,d,\theta)\longrightarrow1,
		\]
		\[
		\Sigma(Q,d,\theta)=\bigl\{\sigma\in\Sym(V)\ :\ m_{\sigma v,\sigma w}=m_{vw},\
		d_{\sigma v}=d_v,\ \theta_{\sigma v}=\theta_v\ \ \forall v,w\bigr\}.
		\]
		The kernel is the \emph{arrow part}: the automorphisms fixing every vertex and permuting parallel
		arrows.  We call the image the \emph{vertex part}.
		\item[(ii)] Choose a $\Sigma$-equivariant labelling of $A$, by labelling one
		representative in each $\Sigma$-orbit of pairs $(v,w)$ and transporting along a transversal.  Then
		\begin{equation}\label{eq:autstructure}
			\Aut(Q,d,\theta)\;\cong\;\Bigl(\prod_{(v,w)\in V\times V}S_{m_{vw}}\Bigr)\rtimes\Sigma(Q,d,\theta),
		\end{equation}
		a generalised wreath product, with one factor $S_{m_O}\wr O$ for each $\Sigma$-orbit $O$ of pairs of
		common multiplicity $m_O$.
	\end{enumerate}

\noindent We provide examples in Appendix \ref{sec:quiverexamples}, which illustrate the
structure of the group.

\subsection{The moduli-compatible normaliser}\label{sub:normalizer}
The descent of \S\ref{sub:descent} works due to the linear automorphisms of the representation space
which normalise the acting group and preserve the linearising character.  Assume that
$\Gbar_{Q,d}$ acts faithfully on $\Rep_{Q,d}$, so that it is a subgroup of $\GL(\Rep_{Q,d})$, and
regard $\chi_\theta$ as a character of $\Gbar_{Q,d}$, which is valid because it is trivial on
$\Delta$.  Put
\begin{equation}\label{eq:normalizer}
N_{Q,d,\theta}\;:=\;\bigl\{\psi\in\GL\bigl(\Rep_{Q,d}\bigr)\ :\
\psi\,\Gbar_{Q,d}\,\psi^{-1}=\Gbar_{Q,d}\ \ \text{and}\ \
\chi_\theta\circ\mathrm{Int}(\psi)=\chi_\theta\bigr\}.
\end{equation}
So $\psi$ lies in $N_{Q,d,\theta}$ when it is linear on $\Rep_{Q,d}$; conjugation by it carries
$\Gbar_{Q,d}$ to itself, so that a
twisted space still carries an action of a form of the acting group; and that conjugation leaves
$\chi_\theta$ unchanged, so that the linearisation, and with it the GIT quotient, descends to $k$.
Here $N_{Q,d,\theta}$ is the quiver
counterpart of the normaliser computed in Lemma \ref{lem:normalizer} for products of Grassmannians.

\begin{lemma}\label{lem:quivernormalizer} $\sA$ lies in the moduli-compatible normaliser, i.e.\
$\sA\subseteq N_{Q,d,\theta}$.
\end{lemma}

\begin{proof}
It is enough to check the two generating parts.  The subgroup $\Gbar_{Q,d}$ normalises itself by
conjugation, and fixes $\chi_\theta$ because a character is invariant under inner automorphisms.
Let $\varphi\in\Aut(Q,d,\theta)$.  By Definition \ref{def:twistgroup} it permutes the summands of
\eqref{eq:repspace} and the factors of \eqref{eq:repgroup} compatibly, and conjugation by it sends
$(g_v)_v$ to $\bigl(g_{\varphi_V^{-1}(v)}\bigr)_v$: an automorphism of $G_{Q,d}$ which carries
$\Delta$ to $\Delta$, hence descends to $\Gbar_{Q,d}$ and normalises it.  It fixes the character
because $\theta'$ of \eqref{eq:character} is $\varphi_V$-invariant --- the sums $\sum_wd_w$ and
$\sum_w\theta_wd_w$ run over all vertices, and $\theta\circ\varphi_V=\theta$ --- so that,
reindexing by $u=\varphi_V^{-1}(v)$,
\[
\chi_\theta\Bigl(\bigl(g_{\varphi_V^{-1}(v)}\bigr)_v\Bigr)
=\prod_{v\in V}\bigl(\det g_{\varphi_V^{-1}(v)}\bigr)^{-\theta'_v}
=\prod_{u\in V}\bigl(\det g_u\bigr)^{-\theta'_{\varphi_V(u)}}
=\prod_{u\in V}\bigl(\det g_u\bigr)^{-\theta'_u}
=\chi_\theta\bigl((g_v)_v\bigr). \qedhere
\]
\end{proof}

\begin{remark}\label{rem:inclusion}
Every class in $H^1\bigl(k,N_{Q,d,\theta}\bigr)$ yields a $k$-form of this triple,
and the forms studied in this paper are those coming from the subgroup $\sA$.  The inclusion is in
general strict, for the following reason.  Write the summand of \eqref{eq:repspace} carried by the
arrows from $v$ to $w$ as $\Mat_{d_w\times d_v}\otimes_kk^{m_{vw}}$, with $k^{m_{vw}}$ spanned by
those arrows.  The acting group moves the first tensor factor alone, by $M\mapsto g_wMg_v^{-1}$, so
the whole of
\[
C\;:=\;\prod_{v,w\in V}\GL_{m_{vw}},
\]
acting on the second factors, centralises $\Gbar_{Q,d}$; conjugation by an element of $C$ is
therefore the identity on $\Gbar_{Q,d}$ and in particular fixes $\chi_\theta$, so that
$C\subseteq N_{Q,d,\theta}$.  The arrow part of $\Aut(Q,d,\theta)$ is only the subgroup of
permutation matrices in $C$, and the inclusion $\sA\subseteq N_{Q,d,\theta}$ is accordingly strict
as soon as some $m_{vw}\ge2$: in Example \ref{ex:twistgroup} one has $C=\GL_2\times\GL_2$, with the
arrow part $S_2\times S_2$ inside it.  

It can, however, be an equality.  For products of Grassmannians the pair
$\bigl(\Rep_{Q,d},\Gbar_{Q,d}\bigr)$ of the $n$-subspace quiver of Example \ref{ex:families}(a) is
replaced by $\bigl(X,\PGL_r^{\Delta}\bigr)$, with $X=\Gr(m,r)^n$ and $\PGL_r$ acting diagonally,
and there $\sA$ acts through $\PGL_r\times S_n$, the vertex part $S_n$ permuting the factors of
$X$.  By Lemma \ref{lem:normalizer} this is the whole of $N_{\Aut(X)}\bigl(\PGL_r^{\Delta}\bigr)$ as
soon as $2m\ne r$, and also for $(m,r)=(1,2)$: there $\sA$ exhausts the moduli-compatible
automorphisms.  For $2m=r$ with $m\ge2$ it is of index two, the missing generator being the duality
$\theta_0:F\mapsto F^{\perp}$ of $\Gr(m,r)$, which is not induced by an automorphism of the quiver
data.
\end{remark}

\subsection{Descent}\label{sub:descent}
Given a twist $c$, choose for each $\tau\in\Gal$ a lift of $c_\tau$ to
$G_{Q,d}(\ks)\rtimes\Aut(Q,d,\theta)$ and define
\begin{equation}\label{eq:compat}
\tau\ast_c M:=c_\tau\cdot\tau(M),\qquad
\tau\ast_c g:=c_\tau\,\tau(g)\,c_\tau^{-1}\qquad
\bigl(M\in\Rep_{Q,d}(\ks),\ g\in G_{Q,d}(\ks)\bigr).
\end{equation}
The first is independent of the chosen lift because $\Delta$ acts trivially on $\Rep_{Q,d}$, the
second because $\Delta$ is central; the cocycle condition $c_{\sigma\tau}=c_\sigma\,\sigma(c_\tau)$
makes both into semilinear actions, and
$\tau\ast_c(g\cdot M)=(\tau\ast_cg)\cdot(\tau\ast_cM)$.  Both descent data are effective, both
schemes being affine, so we obtain $k$-varieties and $k$-groups
\[
\Rep_c,\qquad G_c,\qquad \Gbar_c=G_c/\Delta,
\]
with an action of $G_c$ on $\Rep_c$ defined over $k$.

Here $\Delta$ is unchanged, since $\sA$ fixes the scalars pointwise (Definition
\ref{def:twistgroup}).  Let the vertex orbits of the $\Aut(Q,d,\theta)$-component of $c$ be
$O_1,\dots,O_\nu$, with \'etale algebras $E_j$ of degree $e_j=|O_j|$ and common vertex dimension
$d_{O_j}$.  Since $\Gbar_{Q,d}$ acts on $G_{Q,d}$ by conjugation, the $\Gbar$-component of $c$
twists $G_{Q,d}$ \emph{innerly}, and
\begin{equation}\label{eq:twistedgroup}
G_c\;=\;\prod_{j=1}^{\nu}\Res_{E_j/k}\GL_1(\cA_j),\qquad \Gbar_c=G_c/\Delta,
\end{equation}
where $\cA_j$ is a central simple $E_j$-algebra of degree $d_{O_j}$ determined by $c$; the
projections \eqref{eq:projv} become
$\mathrm{pr}_j:\Gbar_c\to\Res_{E_j/k}\PGL_1(\cA_j)$.  We call $c$ a \emph{pure quiver twist} if its
$\Gbar$-component is trivial; then every $\cA_j$ is split, $\cA_j\cong\Mat_{d_{O_j}}(E_j)$, and
\eqref{eq:twistedgroup} reads $G_c=\prod_j\Res_{E_j/k}\GL_{d_{O_j},E_j}$.  This distinction matters:
for a pure quiver twist the bound of Proposition \ref{prop:quiverindex} is on the \emph{index} of the
generic Brauer class, and in general only on its \emph{period} (Proposition
\ref{prop:quiverindex}(i),(ii)).

Since $\Aut(Q,d,\theta)$ preserves
$\chi_\theta$ and inner twists do not change it, the character descends and we may form
\begin{equation}\label{eq:twistedmoduli}
M_c\;:=\;\Rep_c/\!\!/_{\chi_\theta}G_c,\qquad
M^{gs}_c\;:=\;\Rep^{s}_c/G_c .
\end{equation}

\begin{lemma}\label{lem:qforms}
For every twist $c$:
\begin{enumerate}
\item[(i)] $M_c$ is a $k$-form of $\cM^{\theta\text{-}ss}_{Q,d}$, and $M^{gs}_c$ is a $k$-form of
$\cM^{\theta\text{-}gs}_{Q,d}$;
\item[(ii)] the GIT loci $\Rep^{ss}_c$ and $\Rep^{s}_c$ are open $k$-subschemes of $\Rep_c$ whose
base change to $\ks$ is $\Rep^{\chi_\theta\text{-}ss}_{Q,d,\ks}$, respectively
$\Rep^{\chi_\theta\text{-}s}_{Q,d,\ks}$.
\end{enumerate}
\end{lemma}

\begin{proof}
First, $\Rep_c$ is a $k$-scheme: the $\ast_c$-fixed points form a $k$-vector space $W_c$ with
$W_c\otimes_k\ks=\Rep_{Q,d}(\ks)$, and $\Rep_c$ is its associated affine space, by Lemma
\ref{lem:repaffine}.  So the loci below are subschemes of a $k$-scheme.

GIT (semi)stability for a linearised action of a reductive group commutes with
base field extension \cite[Prop.~2.11]{HS}, and the loci are stable under the twisted semilinear
action \eqref{eq:compat} because $\sA$ preserves $\chi_\theta$; hence they descend to open
$k$-subschemes with the stated base change.  Formation of
$\Proj\bigoplus_nH^0(\Rep,\cL_\theta^{\,n})^{G}$ commutes with the separable base change $\ks/k$,
whence $M_c\times_k\ks\cong\cM^{\theta\text{-}ss}_{Q,d,\ks}$, and similarly for the geometric
quotient on the stable locus.
\end{proof}

\begin{lemma}[Centralising twists are trivial]\label{lem:centralising}
Let $c\in Z^1(\Gal,\sA(\ks))$ be a \emph{pure arrow twist}, that is, one whose $\Gbar$-component and
whose image in $\Sigma(Q,d,\theta)$ are trivial, so that $c$ takes values in the arrow part
$\prod_{v,w}S_{m_{vw}}$ of \eqref{eq:autstructure}.  Then $G_c=G_{Q,d}$ and $\Gbar_c=\Gbar_{Q,d}$
with the same character $\chi_\theta$, and $\Rep_c\cong\Rep_{Q,d}$ $G_{Q,d}$-equivariantly, so that
\[
M_c\;\cong\;\cM^{\theta\text{-}ss}_{Q,d},\qquad
M^{gs}_c\;\cong\;\cM^{\theta\text{-}gs}_{Q,d}\qquad\text{over }k,
\]
compatibly with the generic torsors of \S\ref{sub:brauerclass} and their Brauer classes.
\end{lemma}

\begin{proof}
An element of the arrow part fixes every vertex, so acts trivially on $G_{Q,d}$ and on $\chi_\theta$,
and acts on the summand $\Mat_{d_w\times d_v}\otimes_kk^{m_{vw}}$ of \eqref{eq:repspace} by a
permutation of the second factor; it therefore lies in $C:=\prod_{v,w}\GL_{m_{vw}}$, which
centralises the $G_{Q,d}$-action on $\Rep_{Q,d}$.  The second rule of \eqref{eq:compat} then reads
$\tau\ast_cg=\tau(g)$, so $G_c=G_{Q,d}$, and $\Gbar_c=\Gbar_{Q,d}$ since $\Delta$ is unchanged.  As
$H^1(k,C)=\{1\}$ by Hilbert's Theorem 90, we may write $c_\tau=b\,\tau(b)^{-1}$ with $b\in C(\ks)$ by
Proposition \ref{prop:descenteq}(ii), and the $\ast_c$-fixed space is then $b\cdot\Rep_{Q,d}$ by
Proposition \ref{prop:descenteq}(v).  Thus $M\mapsto b^{-1}M$ is the asserted isomorphism,
equivariant because $b$ centralises the action.  The character being unchanged, the semistable and
stable loci, the quotients and the generic torsors correspond.
\end{proof}

\subsection{No quiver part-twist}\label{no-quiver} This is the situation studied by Hoskins and Schaffhauser \cite{HS}.  Suppose the
$\Aut(Q,d,\theta)$-component of $c$ is trivial, so that $\Gal$ does not move the vertices of $Q$.
Then every vertex orbit is a singleton, and indexing by $v$ rather than by $j$ we have $\nu=\#V$,
$O_v=\{v\}$, $e_v=1$, $E_v=k$ and $d_{O_v}=d_v$.  Accordingly \eqref{eq:Gcintro}  loses its Weil restrictions and reads
\[
G_c\;=\;\prod_{v\in V}\GL_1(\cA_v),\qquad \deg\cA_v\;=\;d_v :
\]
the twist is \emph{inner}, and is given by the central simple $k$-algebras $\cA_v$.  These all
carry the \emph{same} Brauer class.  Indeed
$\Delta=\bigl\{(\lambda I_{d_v})_{v\in V}:\lambda\in\Gm\bigr\}\cong\Gm$, and consider the central
extension
\[
1\longrightarrow\Delta\longrightarrow G_{Q,d}=\prod_{v\in V}\GL_{d_v}
\longrightarrow\Gbar_{Q,d}\longrightarrow1
\]
defining $\Gbar_{Q,d}$, whose map on $\ks$-points is surjective by Hilbert's Theorem 90.  So a
cocycle $c\in Z^1\bigl(\Gal,\Gbar_{Q,d}(\ks)\bigr)$ admits a lift to a $1$-cochain
$\tilde c=(\tilde c_\tau)_\tau$ with values in $G_{Q,d}(\ks)=\prod_v\GL_{d_v}(\ks)$, unique up to
$\Delta(\ks)$, and
\[
\tilde c_\sigma\,\sigma(\tilde c_\tau)\,\tilde c_{\sigma\tau}^{-1}
\;=\;\bigl(\lambda_{\sigma,\tau}I_{d_v}\bigr)_{v\in V},
\qquad \lambda=(\lambda_{\sigma,\tau})\in Z^2\bigl(\Gal,\ks^{\times}\bigr)
\ \text{ independent of }v,
\]
and therefore
\[
[\cA_v]\;=\;[\lambda]\;=:\;\beta\;\in\;\Br(k)\qquad\text{for every }v\in V .
\]
In the exact sequence of pointed sets
\[
H^1\bigl(k,G_{Q,d}\bigr)\longrightarrow H^1\bigl(k,\Gbar_{Q,d}\bigr)
\overset{\delta}{\longrightarrow}H^2(k,\Delta)=\Br(k)
\]
one has $\delta(c)=[\lambda]=\beta$, so $c$ lifts to a $1$-cocycle precisely when $\beta=0$, that is
when every $\cA_v$ is split.
Writing $D$ for the division algebra of class $\beta$ and $d'_v:=d_v/\ind(D)$, one division algebra
therefore represents every vertex:
\[
\cA_v\;\cong\;\Mat_{d'_v}(D),\qquad \GL_1(\cA_v)\;=\;\GL_{d'_v}(D)\qquad(v\in V),
\]
which is the modifying family attached to $D$, with $d=\ind(D)\,d'$.  The condition for such a $D$ to occur at all is the divisibility of
\cite[Prop.~3.14]{HS}: since $d'=d/\ind(D)$ must itself be a dimension vector,
\[
\ind(D)\ \big|\ d_v\qquad\text{for every }v\in V,
\qquad\text{equivalently}\qquad \ind(D)\ \big|\ \gcd\nolimits_v d_v .
\]
In Theorem \ref{thmB} the gcd $g=\gcd_j\bigl(e_jd_{O_j}\bigr)$, taken over the vertex orbits,
therefore degenerates to $\gcd_vd_v$.

\section{Main theorems for a general quiver}\label{sec:main}

\begin{lemma}[The twisted representation space is an affine space]\label{lem:repaffine}
For every twist $c$:
\begin{enumerate}
\item[(i)] the fixed set $W_c:=\Rep_{Q,d}(\ks)^{\ast_c\Gal}$ is a $k$-vector space of dimension
$N=\sum_{a\in A}d_{h(a)}d_{t(a)}$, with $W_c\otimes_k\ks\cong\Rep_{Q,d}(\ks)$;
\item[(ii)] $\Rep_c$ is the affine space attached to $W_c$; in particular there is an isomorphism of
$k$-varieties
\[
\Rep_c\;\cong\;\bbA^{N}_k .
\]
\end{enumerate}
\end{lemma}

\begin{proof}
Every element of $\sA(\ks)$ acts on $\Rep_{Q,d}(\ks)$ by a $\ks$-linear automorphism: the
$\Gbar$-part acts by $M\mapsto\bigl(g_{h(a)}M_ag_{t(a)}^{-1}\bigr)_a$, which is linear in $M$, and
the $\Aut(Q,d,\theta)$-part permutes the summands $\Mat_{d_{h(a)}\times d_{t(a)}}$ of
\eqref{eq:repspace}, which is linear as well.  Hence $\tau\mapsto c_\tau$ is a continuous $1$-cocycle
with values in $\GL\bigl(\Rep_{Q,d}(\ks)\bigr)\cong\GL_N(\ks)$, and \eqref{eq:compat} is a semilinear
action: $\tau\ast_c(\lambda M)=c_\tau\,\tau(\lambda M)=\tau(\lambda)\,(\tau\ast_cM)$ for
$\lambda\in\ks$.  The rest is Proposition \ref{prop:descenteq} applied to the whole affine space
$X=\bbA^{N}_{\ks}=\Rep_{Q,d,\ks}$, whose ideal is zero: by (ii) there the cocycle is a coboundary,
$c_\tau=b\,\tau(b)^{-1}$ with $b\in\GL_N(\ks)$, by (iv) the descended variety is $\bbA^{N}_k$, and
by (v) its rational points are the $\ast_c$-invariants, so that
\[
W_c:=\bigl\{M\in\Rep_{Q,d}(\ks)\ :\ \tau\ast_cM=M\ \ \forall\tau\in\Gal\bigr\}\;=\;b\cdot k^{N}
\]
is a $k$-vector space of dimension $N$ with $W_c\otimes_k\ks=\Rep_{Q,d}(\ks)$, and $\Rep_c$ is its
associated affine space.
\end{proof}

\begin{lemma}[The twisted group is rational]\label{lem:grational}
For every twist $c$:
\begin{enumerate}
\item[(i)] $G_c$ is the unit group of a $k$-algebra $R_c$ with
$R_c\otimes_k\ks\cong\prod_v\Mat_{d_v}(\ks)$, hence a dense open subscheme of an affine space of
dimension $N'=\sum_vd_v^2$;
\item[(ii)] $\Gbar_c=G_c/\Delta$ is a $k$-rational variety of dimension $N'-1$, birational to a
dense open subscheme of $\bbA^{N'-1}_k$.
\end{enumerate}
\end{lemma}

\begin{proof}
Let $R:=\prod_{v\in V}\Mat_{d_v}$, a $k$-algebra with $G_{Q,d}=R^{\times}$.  The group $\sA$ acts on
$R$ by $k$-algebra automorphisms --- $\Gbar$ by conjugation, $\Aut(Q,d,\theta)$ by permuting factors
--- so the twisted semilinear action \eqref{eq:compat} is by $\ks$-algebra automorphisms and descends
to a $k$-algebra $R_c$ with $R_c\otimes_k\ks\cong R\otimes_k\ks$; as in Lemma \ref{lem:repaffine},
$R_c$ is a $k$-vector space of dimension $N'$.  Its unit group is $G_c$, the complement in
$\bbA(R_c)$ of the hypersurface where the reduced norm vanishes; hence $G_c$ is open and dense in
$\bbA(R_c)\cong\bbA^{N'}_k$.

The subgroup $\Delta$ consists of the scalars $\lambda\cdot1_{R}$ and is fixed pointwise by $\sA$, so
$\Delta\subset G_c$ is the group of scalars of $R_c$, acting on $\bbA(R_c)$ by scalar
multiplication.  Fix a $k$-linear form $\ell$ on $R_c$ with $\ell(1)\ne0$, possible since
$1\ne0$ in $R_c$, and put
\[
U\;:=\;G_c\cap\{\ell\ne0\},\qquad S\;:=\;G_c\cap\{\ell=1\} .
\]
Then $1\in U$ and $\ell(1)^{-1}\cdot1\in S$, so both are nonempty; $U$ is open in $G_c$ and hence
dense, $G_c$ being open in the irreducible $\bbA(R_c)$, and $S$ is an open subscheme of the affine
hyperplane $\{\ell=1\}\cong\bbA^{N'-1}_k$, because $G_c$ is open in $\bbA(R_c)$.  As $\Delta$ acts by scalar multiplication we have $\ell(\lambda g)=\lambda\,\ell(g)$,
so $U$ is $\Delta$-stable, and the morphism
\[
U\;\longrightarrow\;S\times\Gm,\qquad g\;\longmapsto\;\bigl(\ell(g)^{-1}g,\ \ell(g)\bigr),
\]
is an isomorphism of $k$-varieties with inverse $(s,\lambda)\mapsto\lambda s$.  It is
$\Delta$-equivariant for the action of $\Delta\cong\Gm$ by multiplication on the second factor
alone, so $U$ is a trivial $\Delta$-torsor over $S$ with quotient map the first projection; thus
$U/\Delta\cong S$ as $k$-varieties, and not merely orbit by orbit.  Since $U$ is open and
$\Delta$-stable it is the full preimage of its image under $G_c\to\Gbar_c$, so $U/\Delta\to\Gbar_c$
is an open immersion, with dense image because $U$ is dense in $G_c$.  Hence
\[
\Gbar_c\;\supseteq\;U/\Delta\;\cong\;S\;=\;G_c\cap\{\ell=1\}\ \subseteq\ \bbA^{N'-1}_k ,
\]
a dense open subscheme of an affine space, and $\Gbar_c$ is $k$-rational of dimension $N'-1$.
\end{proof}

\subsection{Unirationality of every form}\label{sub:unirat}

\begin{theorem}\label{thm:quiverunirat}
Let $(Q,d,\theta)$ be an arbitrary finite quiver with an arbitrary dimension vector and stability
parameter over an arbitrary field $k$, and assume $\Rep^{\chi_\theta\text{-}ss}_{Q,d,\ks}\ne\emptyset$.
Then for \emph{every} twist $c\in Z^1(\Gal,\sA(\ks))$:
\begin{enumerate}
\item[(i)] the $k$-form $M_c$ is $k$-unirational;
\item[(ii)] if $k$ is infinite, then $M_c(k)$ is Zariski dense in $M_c$; in particular
$M_c(k)\ne\emptyset$.
\end{enumerate}
\end{theorem}

\begin{proof}
(i) By Lemma \ref{lem:repaffine}, $\Rep_c\cong\bbA^N_k$, and by Lemma \ref{lem:qforms} the locus
$\Rep^{ss}_c$ is a nonempty open subscheme of it, hence dense.  The quotient map
$\pi_c:\Rep^{ss}_c\to M_c$ is defined over $k$ and surjective, so $M_c$ is dominated by a
$k$-rational variety.

(ii) For $k$ infinite the $k$-points of a dense open subscheme of $\bbA^N_k$ are dense, so those of
$\Rep^{ss}_c$ are, and $\pi_c$ carries them to a dense set of $k$-points of $M_c$.
\end{proof}

\subsection{The Brauer class of the generic torsor}\label{sub:brauerclass}
Assume $(\star)$, and recall the conventions \emph{(G1)}, \emph{(G2)} of \S\ref{sub:groups}: the
torsor below is a $\Gbar_c$-torsor.
By Lemma \ref{lem:stabdelta} the map $\Rep^{s}_c\dashrightarrow M^{gs}_c$ is generically a
$\Gbar_c$-torsor: there are dense open subschemes $U\subseteq\Rep^{s}_c$ and
$\Omega\subseteq M^{gs}_c$, defined over $k$, with $U\to\Omega$ a $\Gbar_c$-torsor.  Put $K:=k(M_c)=k(\Rep_c)^{G_c}$ and
\begin{equation}\label{eq:alphaq}
\alpha\;:=\;\bigl[\,U\times_\Omega\Spec K\,\bigr]\;\in\;H^1(K,\Gbar_c),
\end{equation}
the class of the generic fibre, and let $[\cA_\alpha]\in\Br(K)$ be its image under the connecting map
$H^1(K,\Gbar_c)\to H^2(K,\Delta)=\Br(K)$ attached to the central extension
\begin{equation}\label{eq:centralext}
1\longrightarrow\Delta\longrightarrow G_c\longrightarrow\Gbar_c\longrightarrow1,
\qquad \Delta\cong\Gm .
\end{equation}
Let $O_1,\dots,O_\nu$ be the orbits of $\Gal$ acting on $V(\ks)$ through the
$\Aut(Q,d,\theta)$-component of $c$, and for each $j$ let
\begin{itemize}
\item $E_j$ be the \'etale $k$-algebra of $O_j$, a field, separable over $k$ of degree
$e_j:=\dim_kE_j=|O_j|$;
\item $d_{O_j}$ be the common value of $d_v$ for $v\in O_j$.
\end{itemize}

Fix $j$, let $\mathrm{pr}_j:\Gbar_c\to\Res_{E_j/k}\PGL_1(\cA_j)$ be the projection of
\S\ref{sub:descent}, and let $\delta_j$ be the connecting map attached in the same way to
\begin{equation}\label{eq:centralextj}
1\longrightarrow\Res_{E_j/k}\Gm\longrightarrow\Res_{E_j/k}\GL_1(\cA_j)
\longrightarrow\Res_{E_j/k}\PGL_1(\cA_j)\longrightarrow1 ,
\end{equation}
which for a pure quiver twist, $\cA_j$ being split, is
$1\to\Res_{E_j/k}\Gm\to\Res_{E_j/k}\GL_{d_{O_j},E_j}\to\Res_{E_j/k}\PGL_{d_{O_j},E_j}\to1$.  The
$j$-th projection of \eqref{eq:twistedgroup} carries $\Delta$ into the centre,
\[
\begin{array}{ccc}
G_c & \longrightarrow & \Res_{E_j/k}\GL_1(\cA_j)\\[2pt]
\upinto & & \upinto\\[2pt]
\Delta & \longrightarrow & \Res_{E_j/k}\Gm\\[4pt]
(\lambda I_{d_v})_v & \longmapsto & \lambda\cdot1_{\cA_j} ,
\end{array}
\]
so that on $\Delta\cong\Gm$ it is the unit of adjunction $u$, and $\mathrm{pr}_j$ is a morphism
from \eqref{eq:centralext} to \eqref{eq:centralextj}.  The square
\begin{equation}\label{eq:deltasquare}
\begin{CD}
H^1\bigl(K,\Gbar_c\bigr) @>{\ \delta_c\ }>> \Br(K)\\
@V{\mathrm{pr}_{j*}}VV @VV{u_*\,=\,\mathrm{res}_{E_j\otimes_kK/K}}V\\
H^1\bigl(K,\Res_{E_j/k}\PGL_1(\cA_j)\bigr) @>{\ \delta_j\ }>> \Br\bigl(E_j\otimes_kK\bigr)
\end{CD}
\end{equation}
then commutes by functoriality of the connecting map \cite[Ch.~I, \S5.7]{Se2}.  Now
$\PGL_1(\cA_j)=\Aut(\cA_j)$ by Noether--Skolem, so that
$H^1\bigl(E_j\otimes_kK,\PGL_1(\cA_j)\bigr)$ classifies the central simple
$E_j\otimes_kK$-algebras of degree $d_{O_j}$ \cite[\S2.4]{GS}; write $A_j$ for the one corresponding to $\mathrm{pr}_{j*}\alpha$.  Going round
\eqref{eq:deltasquare} therefore gives
\begin{equation}\label{eq:deltacompat}
\mathrm{res}_{E_j\otimes_kK/K}\bigl([\cA_\alpha]\bigr)\;=\;
\delta_j\bigl(\mathrm{pr}_{j*}\alpha\bigr)\;=\;[A_j]-[\cA_j]_{E_j\otimes K}
\qquad\text{in }\Br\bigl(E_j\otimes_kK\bigr).
\end{equation}
the second equality being the standard computation for the inner form $\PGL_1(\cA_j)$, in which
$[A_j]$ differs from the base point $[\cA_j]$ by $\delta_j$ of the twisting cocycle
\cite[Rem.~2.4.4]{GS}.  For a pure quiver twist $\cA_j\cong\Mat_{d_{O_j}}(E_j)$ is split, so that $[\cA_j]=0$ and
$A_j$ is simply the algebra classified by $\mathrm{pr}_{j*}\alpha$.

\begin{lemma}[Comparison of connecting maps]\label{lem:brauercompare}
With the notation above:
\begin{enumerate}
\item[(i)] $\per\bigl([\cA_\alpha]_{E_j\otimes K}\bigr)\mid d_{O_j}$;
\item[(ii)] if $c$ is a pure quiver twist, so that $\cA_j$ is split, then
$[\cA_\alpha]_{E_j\otimes K}=[A_j]$ and the stronger conclusion
$\ind\bigl([\cA_\alpha]_{E_j\otimes K}\bigr)\mid d_{O_j}$ holds.
\end{enumerate}
\end{lemma}

\begin{proof}
(i) By \eqref{eq:deltacompat}, $[\cA_\alpha]_{E_j\otimes K}$ is a difference of two Brauer
classes each of index dividing $d_{O_j}$, hence each of period dividing $d_{O_j}$; the classes of
period dividing $d_{O_j}$ form a subgroup, so the difference has period dividing $d_{O_j}$ as well.

(ii) If $\cA_j$ is split then $[\cA_j]=0$, so \eqref{eq:deltacompat} gives
$[\cA_\alpha]_{E_j\otimes K}=[A_j]$, the class of an algebra of degree $d_{O_j}$.
\end{proof}

\begin{proposition}[Index bound]\label{prop:quiverindex}
With the orbit data above:
\begin{enumerate}
\item[(i)] for every twist $c$,
\begin{equation}\label{eq:quiverindex}
\per\,[\cA_\alpha]\ \Big|\ \gcd\bigl(e_1d_{O_1},\ \dots,\ e_\nu d_{O_\nu}\bigr)=:g;
\end{equation}
\item[(ii)] if $c$ is a pure quiver twist, the same divisibility holds for the index:
$\ind\,[\cA_\alpha]\mid g$;
\end{enumerate}
\end{proposition}

\begin{proof}
For (i), write $E_j\otimes_kK=\prod_lR_{jl}$ with $R_{jl}/K$ finite field extensions, so that
$\sum_l[R_{jl}:K]=\dim_kE_j=e_j$.  Restricting Lemma \ref{lem:brauercompare}(i) to the factor $R_{jl}$ gives
$\per[\cA_\alpha]_{R_{jl}}\mid d_{O_j}$.  Now for any finite field extension $R/K$ and any
$\beta\in\Br(K)$ one has
\begin{equation}\label{eq:perrestr}
\per(\beta)\ \big|\ [R:K]\cdot\per(\beta_R),
\end{equation}
since $\mathrm{res}_{R/K}\bigl(\per(\beta_R)\,\beta\bigr)=0$ and
$\mathrm{cor}_{R/K}\circ\mathrm{res}_{R/K}$ is multiplication by $[R:K]$
\cite[Prop.~4.2.10]{GS}.  Hence $\per[\cA_\alpha]\mid[R_{jl}:K]\,d_{O_j}$ for every $l$, so
$\per[\cA_\alpha]\mid d_{O_j}\gcd_l[R_{jl}:K]$, and $\gcd_l[R_{jl}:K]$ divides
$\sum_l[R_{jl}:K]=e_j$.  Thus $\per[\cA_\alpha]\mid e_jd_{O_j}$ for every $j$, which is
\eqref{eq:quiverindex}.

For (ii), repeat the same computation with the index in place of the period, using
Lemma \ref{lem:brauercompare}(ii) together with
\eqref{eq:indexrestr} in place of \eqref{eq:perrestr}.
\end{proof}

\subsection{Stable rationality}\label{sub:quiverstable}

\begin{proposition}\label{prop:quiverstable}
Assume $(\star)$ and $\alpha=0$ --- for instance, by Proposition \ref{prop:quiverindex},
whenever $\gcd_j\bigl(e_jd_{O_j}\bigr)=1$.  Then:
\begin{enumerate}
\item[(i)] the generic torsor $\Rep^{s}_c\dashrightarrow M^{gs}_c$ admits a rational section defined
over $k$;
\item[(ii)] $k(\Rep_c)=K\bigl(\Gbar_c\bigr)=K(t_1,\dots,t_{N'-1})$;
\item[(iii)] $M_c$ is stably $k$-rational: $k(M_c)(t_1,\dots,t_{N'-1})$ is purely transcendental
over $k$, of transcendence degree $N$.
\end{enumerate}
\end{proposition}

\begin{proof}
If $\alpha=0$ the generic fibre is a trivial $\Gbar_c$-torsor, hence has a $K$-point, which is a
rational section, and is isomorphic to $\Gbar_{c,K}$; so $k(\Rep_c)=K(\Gbar_c)$, purely
transcendental over $K$ of degree $N'-1$ by Lemma \ref{lem:grational}.  By Lemma
\ref{lem:repaffine}, $k(\Rep_c)$ is purely transcendental over $k$ of degree $N$.

For the sufficiency of the gcd condition, note first that the kernel of
$\delta_c:H^1(K,\Gbar_c)\to H^2(K,\Delta)$ is the image of $H^1(K,G_c)$, by exactness of
\eqref{eq:centralext}.  By \eqref{eq:twistedgroup}, $G_c=\prod_j\Res_{E_j/k}\GL_1(\cA_j)$, so
$H^1(K,G_c)=\{1\}$ by Lemma \ref{lem:shapiro}; hence $\delta_c$ is injective and $\alpha=0$ if and
only if $[\cA_\alpha]=0$.  Finally, if $g=\gcd_j(e_jd_{O_j})=1$ then
$\per[\cA_\alpha]\mid g=1$ by Proposition \ref{prop:quiverindex}(i), so $[\cA_\alpha]=0$.
\end{proof}

\section{Products of Grassmannians}\label{sec:grass}

From here on we specialise.  Throughout this section $r\ge2$ and $1\le m\le r-1$ are integers,
$V=k^r$, and
\begin{equation}\label{eq:Xdef}
X\;=\;X(m,r,n)\;:=\;\Gr(m,r)^{\,n},
\end{equation}
with $\PGL_r$ acting diagonally and with the symmetric linearisation
$L=\boxtimes_{i=1}^n\cO_{\Gr}(1)$ from the Pl\"ucker embeddings.  We write
\[
M\;=\;M(m,r,n)\;:=\;X^{ss}/\!\!/\PGL_r .
\]
For $(m,r)=(1,2)$ this is $M^{\mathrm{GIT}}_{0,n}$ of \eqref{eq:M0n}, and for $m=1$ it is the moduli
of $n$ ordered points in $\bbP^{r-1}$.  Below, $(\star)$ is the hypothesis of Definition
\ref{def:starq}, which here reads $X^{s}_{\ks}\ne\emptyset$.

\subsection{Automorphisms, and the forms of the pair}\label{sub:grassforms}
Recall Chow's theorem \cite{Ch}: for $1\le m\le r-1$ and $r\ge2$,
\[
\Aut\bigl(\Gr(m,r)\bigr)\;=\;
\begin{cases}
\PGL_r, & 2m\ne r\ \text{ or }\ (m,r)=(1,2),\\[2pt]
\PGL_r\rtimes\langle\theta_0\rangle, & 2m=r\ \text{ and }\ m\ge2,
\end{cases}
\]
where $\theta_0$ is induced by the duality $F\mapsto F^{\perp}\subset V^{\vee}$ composed with a fixed
identification $V\cong V^{\vee}$; on $\PGL_r$ it is the outer automorphism $g\mapsto(g^{T})^{-1}$.
When $2m=r$ and a symplectic (resp.\ quadratic) form is fixed on $V$, $\theta_0$ is the duality
involution $\delta_r(F)=F^{\perp\omega}$ (resp.\ $F^{\perp q}$) given by the corresponding orthogonal
complement.  The case $(m,r)=(1,2)$ has to be excluded from the second line: a symplectic form on a
plane makes every line isotropic, so $\delta_2(F)=F$ and $\theta_0$ is the identity, in accordance
with $\Gr(1,2)=\bbP^1$ and $\Aut(\bbP^1)=\PGL_2$; equivalently $g\mapsto(g^{T})^{-1}$ is inner on
$\PGL_2$.

\begin{lemma}[Moduli-compatible automorphisms]\label{lem:normalizer}
Let $n\ge1$ and let $\PGL_r^{\Delta}\subset\Aut(X)$ be the diagonal subgroup.  Then
\[
N_{\Aut(X)}\bigl(\PGL_r^{\Delta}\bigr)\;\cong\;
\begin{cases}
\PGL_r\times S_n, & 2m\ne r\ \text{ or }\ (m,r)=(1,2),\\
(\PGL_r\rtimes\bbZ/2)\times S_n, & 2m=r\ \text{ and }\ m\ge2,
\end{cases}
\]
with $\PGL_r$ (resp.\ $\PGL_r\rtimes\bbZ/2$) embedded diagonally and the products direct.
\end{lemma}

\begin{proof}
Now $\Aut(X)=\Aut(\Gr(m,r))^n\rtimes S_n$; write an element as
$(h;\sigma)$ with $h=(h_i)$.  As $S_n$ centralises $\PGL_r^{\Delta}$, it suffices to determine which
$h$ normalise it.  In the first case, that is when $2m\ne r$ or $(m,r)=(1,2)$, Chow's theorem gives
$h_i=g_i\in\PGL_r$, and the condition $h_igh_i^{-1}=h_jgh_j^{-1}$ for all $g$ says that
$h_j^{-1}h_i$ is central, hence trivial, so $h$ is diagonal.  In the second, when $2m=r$ and
$m\ge2$, write $h_i=g_i\theta_0^{\varepsilon_i}$; if $\varepsilon_i\ne\varepsilon_j$ for some $i,j$
then $\theta_0$ would be inner, which for $m\ge2$ it is not.  Hence all $\varepsilon_i$ agree and, as before, all $g_i$ agree.
The products are direct because permuting equal entries of a constant tuple does nothing.
\end{proof}

By Lemma \ref{lem:normalizer}, cocycles $\rho\in H^1(k,S_n)$ --- equivalently degree $n$ \'etale
$k$-algebras $E$ --- twist the pair $(X,\PGL_r^{\Delta})$ without twisting $\PGL_r$.  This is the
$\Aut(Q,d,\theta)=S_n$ of Example \ref{ex:families}(a), and the next proposition identifies the
resulting $\Rep_c$ geometrically.

\begin{proposition}\label{prop:weil}
Let $E$ correspond to $\rho\in H^1(k,S_n)$.  Then:
\begin{enumerate}
\item[(i)] the twisted variety is a Weil restriction,
\[
X_E\;:=\;{}^{\rho}X\;\cong\;\Res_{E/k}\Gr(m,r)_E ;
\]
\item[(ii)] the diagonal $\PGL_r$-action descends to an untwisted action of the \emph{split} group
$\PGL_{r,k}$, namely the composite
$\PGL_{r,k}\to\Res_{E/k}\PGL_{r,E}\to\Aut(X_E)$ of the unit of adjunction with the tautological
action;
\item[(iii)] $X_E$ represents the functor
\[
T\;\longmapsto\;\bigl\{\text{$E\otimes_k\cO_T$-submodules }\cS\subset V\otimes_kE\otimes_k\cO_T
\text{ which are locally free direct summands of rank }m\bigr\};
\]
\item[(iv)] $M_E:=X_E^{ss}/\!\!/\PGL_r$ is the form $M_c$ of \eqref{eq:twistedmoduli} attached to the
corresponding twist $c$.
\end{enumerate}
\end{proposition}

\begin{proof}
Functorially $X=\mathrm{Map}\bigl(\{1,\dots,n\},\Gr(m,r)\bigr)$; twisting the index set by $\rho$
replaces it by $\Spec E$, and $\mathrm{Map}(\Spec E,\Gr(m,r))$ is by definition
$\Res_{E/k}\Gr(m,r)_E$.  Since $\rho$ has trivial component in $\Aut(\Gr(m,r))$, the diagonal
subgroup is fixed pointwise by $\Gal$ and descends.  The functorial description is the Weil
restriction of the functor represented by $\Gr(m,r)_E$.  The last assertion is Proposition
\ref{prop:weil}(iii) together with Lemma \ref{lem:qforms} and the identification of
$(\Rep_c,G_c)$ with $(W,H)$ in \S\ref{sub:dictionary}.  Compare \cite[Lem.~4.3, Lem.~4.4]{Iy2},
which is the case $(m,r)=(1,2)$.
\end{proof}

\subsection{The subspace quiver}\label{sub:dictionary}
Let $Q$ be the $n$-subspace quiver of Example \ref{ex:P1n}, now with
\begin{equation}\label{eq:dsubspace}
d\;=\;(m,\dots,m;r),\qquad \theta\;=\;(r,\dots,r;-nm)\ \text{ up to scaling},
\end{equation}
so that $\Rep_{Q,d}=\Hom(k^m,V)^{\oplus n}$, $G_{Q,d}=\GL_m^{\,n}\times\GL_r$, and
$N=rmn$, $N'=nm^2+r^2$.  For a degree $n$ \'etale $k$-algebra $E$ put
\begin{equation}\label{eq:linmodel}
P:=E^m,\quad V_E:=V\otimes_kE,\quad W:=\Hom_E(P,V_E)\cong\Mat_{r\times m}(E),\quad
G':=\Res_{E/k}\GL_{m,E},
\end{equation}
with $H:=\GL(V)\times G'$ acting on $W$ by $(g,h)\cdot\varphi=(g\otimes1)\circ\varphi\circ h^{-1}$,
and let $W^{o}\subseteq W$ be the open locus of split $E$-monomorphisms.  Then $W^{o}\to X_E$,
$\varphi\mapsto\im\varphi$, is the frame bundle of the tautological submodule of Proposition
\ref{prop:weil}, hence a Zariski-locally trivial $G'$-torsor, and $k(X_E)=k(W)^{G'}$,
$k(M_E)=k(W)^{H}$.  For $E=k^n$ the pair $(W,H)$ is $(\Rep_{Q,d},G_{Q,d})$, and the moduli space of
\eqref{eq:dsubspace} is
\begin{equation}\label{eq:dictionary}
\cM^{\theta\text{-}ss}_{Q,d}\;=\;M(m,r,n).
\end{equation}

For $(m,r)=(1,2)$ this identifies $M_E$ with a quotient of $\Res_{E/k}\bbA^1$ by the M\"obius
action $y\mapsto(c+dy)(a+by)^{-1}$: the model underlying \cite{FR} and \cite[\S4,\S10]{Iy2}.

\subsection{The twisted parameter space}\label{sub:param}

\begin{theorem}\label{thm:XErational}
Let $E$ be any degree $n$ \'etale $k$-algebra.  Then:
\begin{enumerate}
\item[(i)] $X_E=\Res_{E/k}\Gr(m,r)_E$ contains a dense open subscheme isomorphic to
$\bbA^{nm(r-m)}_k$; in particular $X_E$ is $k$-rational.
\item[(ii)] if $k$ is infinite, $X_E(k)$ is Zariski dense in $X_E$;
\item[(iii)] if moreover $X^{ss}\ne\emptyset$, then $M_E$ is $k$-unirational, and for $k$ infinite
$M_E(k)$ is Zariski dense in $M_E$.
\end{enumerate}
\end{theorem}

\begin{proof}
Weil restriction along a finite \'etale algebra splits as a product over the field factors of $E$, so
it suffices to treat $E=L$ a finite separable field extension of degree $d$.  The big cell
$\bbA^{m(r-m)}\subset\Gr(m,r)$ --- the locus of $m$-planes that are graphs over a fixed coordinate
$m$-plane --- is a dense open subscheme defined over the prime field.  By Lemma \ref{lem:weilres}(iii),(v),
$X_L$ therefore contains a dense open affine space and is $k$-rational.  The assertions about $M_E$ now follow from
Theorem \ref{thm:quiverunirat}.
\end{proof}

Let
\[
\cP_E\;:=\;\Res_{E/k}\Mat_{r,E}\times_k\Res_{E/k}\Mat_{r,E},
\]
an affine space over $k$ of dimension $2nr^2$ by Lemma \ref{lem:weilres}(v), containing as a dense
open subscheme the locus where both factors are invertible, namely
$\Res_{E/k}\GL_{r,E}\times\Res_{E/k}\GL_{r,E}$; and fix an $E$-point $F_0\in\Gr(m,r)(E)$.  For
$v=(A,B)\in\cP_E$ put
\[
\gamma_v:\ \bbP^1_k\dashrightarrow X_E,\qquad t\longmapsto (A+tB)\cdot F_0 ,
\]
defined at every $t$ for which $A+tB$ is invertible.  

\begin{proposition}[M\"obius curves]\label{prop:mobius}
\leavevmode
\begin{enumerate}
\item[(i)] $\cP_E$ is a $k$-rational variety of dimension $2nr^2$, with Zariski dense $k$-points
when $k$ is infinite;
\item[(ii)] the curves $\gamma_v$ with $v$ a $k$-point sweep out a dense subset of $X_E$, and
composing with the quotient map gives a dense family of $k$-rational curves on $M_E$.
\end{enumerate}
\end{proposition}

\begin{proof}
By Lemma \ref{lem:weilres}(v) the space $\cP_E$ is an affine space of dimension $2nr^2$ over $k$,
whence (i).

Throughout, $v=(A,B)$ is taken in the open locus $W\subseteq\cP_E$ on which
$\det(A+tB)$ does not vanish identically in $t$; it is dense, containing $(I_r,0)$, and for
$v\in W$ the pencil $\gamma_v$ is defined at every $t$ with $A+tB$ invertible, hence on a dense
open subset of $\bbP^1_k$.  The action map $\Res_{E/k}\GL_{r,E}\times X_E\to X_E$ is defined over
$k$ and $\Res_{E/k}\PGL_{r,E}$ acts transitively on $X_E$ over $\ks$, so already the orbit map
$g\mapsto g\cdot F_0$ is dominant, and a fortiori so is the evaluation of the pencils
$t\mapsto(A+tB)F_0$ on $W$, which meet the orbit map at $t=0$, where $A$ is invertible.  Density of
$k$-points on $\cP_E$ gives density of the images, as in \cite[Thm.~4.11]{Iy2}.

Finally each $\gamma_v$ is a morphism on all of $\bbP^1_k$: the source is a smooth curve and the
target is proper, since $X_E\times_k\ks\cong\Gr(m,r)^n_{\ks}$ by Lemma \ref{lem:weilres}(iv) and
properness descends along $\ks/k$.
\end{proof}

\subsection{The index bound, and stable rationality}\label{sub:index}
Assume $(\star)$.  Put $K:=k(M_E)$.  The quotient map $X_E\dashrightarrow M_E$ is generically a
$\PGL_r$-torsor, of some class $\alpha\in H^1(K,\PGL_r)$, with associated central simple algebra
$A/K$ of degree $r$.

\begin{theorem}\label{thm:index}
Let $L_1,\dots,L_s$ be the field factors of $E$, $d_i=[L_i:k]$ and $\delta=\gcd_id_i$.  The
tautological family induces, for each $i$, a right ideal of reduced dimension $m$ in
$A\otimes_K(L_i\otimes_kK)$, whence $\ind(A)\mid md_i$.  This implies:
\begin{enumerate}
\item[(i)] the divisibility
\begin{equation}\label{eq:indexgrass}
\ind(A)\ \Big|\ \gcd\bigl(r,\ md_1,\ \dots,\ md_s\bigr)\;=\;\gcd(r,m\delta),
\end{equation}
and in particular $\ind(A)\mid\gcd(r,m)$ for $E$ split;
\item[(ii)] if $\gcd(r,m\delta)=1$ then $\alpha=0$, i.e.\ $A\cong M_r(K)$, the quotient map
$X_E\dashrightarrow M_E$ admits a rational section defined over $k$, and
$X_E\sim_kM_E\times\PGL_r$ with $k(X_E)=K(\PGL_{r,K})$;
\item[(iii)] in that case $M_E$ is stably $k$-rational, with an isomorphism of fields over $k$
\[
k(M_E)\bigl(t_1,\dots,t_{r^2-1}\bigr)\;\cong\;k\bigl(x_1,\dots,x_{N_1}\bigr),\qquad N_1=nm(r-m).
\]
\end{enumerate}
\end{theorem}

\begin{proof}
We give the geometric argument, which is Proposition \ref{prop:quiverindex} made explicit.  Over the
torsor $U\to\Omega$ of \S\ref{sub:brauerclass} the constant sheaf $\End(V)\otimes_k\cO_U$ is
$\PGL_r$-equivariant for conjugation, hence descends to a sheaf $\cA$ of Azumaya
$\cO_\Omega$-algebras of degree $r$ with class $\alpha$; likewise $\End_E(V_E)\otimes\cO_U$ descends
to $\cA\otimes_kE$.  The tautological family $\cS\subset V_E\otimes\cO_{X_E}$ of Proposition
\ref{prop:weil} is not equivariant, because $V$ is not, but the associated family of right ideals
\[
\cI\;:=\;\bigl\{f\in\End_E(V_E)\otimes\cO_U\ :\ \im f\subset\cS\bigr\}
\]
is: from $\cS_{g\cdot x}=g\,\cS_x$ one gets $\cI_{g\cdot x}=g\,\cI_x\,g^{-1}$, which is exactly
equivariance for conjugation.  So $\cI$ descends to a right ideal of $\cA\otimes_kE$ of reduced
dimension $m$, and at the generic point to a right ideal of $A\otimes_K(E\otimes_kK)$ of reduced
dimension $m$.

Fix $i$ and write $L_i\otimes_kK=\prod_jR_{ij}$ with $R_{ij}/K$ finite field extensions,
$\sum_j[R_{ij}:K]=d_i$.  Projecting the ideal to the factor $(i,j)$ gives a right ideal of
$A\otimes_KR_{ij}$ of reduced dimension $m$, so $\SB_m(A_{R_{ij}})(R_{ij})\ne\emptyset$ and
$\ind(A_{R_{ij}})\mid m$ \cite[\S1.C]{KMRT}.  By \eqref{eq:indexrestr},
$\ind(A)\mid m[R_{ij}:K]$ for every $j$, hence $\ind(A)\mid m\gcd_j[R_{ij}:K]$, and
$\gcd_j[R_{ij}:K]$ divides $\sum_j[R_{ij}:K]=d_i$.  Thus $\ind(A)\mid md_i$ for every $i$, and
finally $\ind(A)\mid\deg A=r$.

For (ii), $\gcd(r,m\delta)=1$ forces $\ind(A)=1$ by \eqref{eq:indexgrass}, so
$A\cong M_r(K)$ and $\alpha$ is trivial; the generic fibre is then a trivial $\PGL_r$-torsor and has
a $K$-point, which is a rational section, and a trivial torsor is isomorphic to the group, whence
$k(X_E)=K(\PGL_{r,K})$.

Part (iii) is Proposition \ref{prop:quiverstable} in this case, the hypothesis $\alpha=0$ being
supplied by (ii).  The transcendence degrees are the ones of the present model: $\PGL_r$ is rational
over any field, being the complement of the determinant hypersurface in
$\bbP(\Mat_r)\cong\bbP^{r^2-1}$, so $K(\PGL_{r,K})=K(t_1,\dots,t_{r^2-1})$, while
$k(X_E)=k(x_1,\dots,x_{N_1})$ with $N_1=\dim X_E=nm(r-m)$ by Theorem \ref{thm:XErational}.
\end{proof}

\begin{corollary}[Odd and even rank]\label{cor:oddrank}
Let $X=\Gr(m,r)^n$ and assume $(\star)$.  Then:
\begin{enumerate}
\item[(i)] if $r=2m+1$ is odd and some field factor of $E$ has degree prime to $r$ --- in
particular if $E$ has a split factor --- then $M_E$ is stably $k$-rational;
\item[(ii)] if $r=2m$ is even with $m\ge2$, and $n\ge5$ and $E$ has at least three split factors,
then the class $\alpha$ is nonzero.
\end{enumerate}
\end{corollary}

\begin{proof}
(i) Here $\gcd(r,m)=\gcd(2m+1,m)=1$, so $\gcd(r,m\delta)=\gcd(r,\delta)$, and a field factor of
degree prime to $r$ forces $\gcd(r,\delta)=1$; Theorem \ref{thm:index}(iii) applies.  (ii) Here $p:=r/m=2$.  Normalising
$p$ of the $m$-planes to a decomposition of $V$ into coordinate $m$-planes and the next one to the
diagonal, as in Lemma \ref{lem:frame}, leaves the remaining $n-p-1$ planes as $(p-1)$-tuples of
$m\times m$ matrices acted on by the diagonal $\PGL_m$ by simultaneous conjugation; three split
factors make this normalisation defined over $k$, and $n\ge5$ gives $(p-1)(n-p-1)\ge2$.  Write $\ell:=(p-1)(n-p-1)\ge2$ for the
resulting number of matrices.  For $m\ge2$ and $\ell\ge2$ the action of $\PGL_m$ on $\Mat_m^{\ell}$
is generically free, so $\Mat_m^{\ell}\dashrightarrow\Mat_m^{\ell}/\!\!/\PGL_m$ is generically a
$\PGL_m$-torsor, and the central simple algebra it determines over the invariant field
$k\bigl(\Mat_m^{\ell}\bigr)^{\PGL_m}$ is by construction the generic division algebra $UD(m,\ell)$
of degree $m$; being a division algebra it has index $m>1$, so $\alpha\ne0$ \cite{Pr}.
\end{proof}

\subsection{Rationality for $m=1$, $r\ge2$ and $E\cong k^{\,r+1}\times E''$}\label{sub:m1}
For $m=1$, the forms of $M(1,r,n)$ are shown to be $k$-rational in this subsection.

\begin{theorem}\label{thm:m1rational}
Let $m=1$, $r\ge2$ and $n\ge r+1$, and assume $(\star)$.  Let $E$ be a degree $n$ \'etale
$k$-algebra with at least $r+1$ split factors, say $E\cong k^{\,r+1}\times E''$ with $E''$ of degree
$n-r-1$.  Then:
\begin{enumerate}
\item[(i)] $M_E$ is $k$-rational, birational to $\bbA^{\,n(r-1)-(r^2-1)}_k$;
\item[(ii)] in particular, taking $E=k^n$, the split space
$M(1,r,n)=(\bbP^{r-1})^{n}/\!\!/\PGL_r$ is $k$-rational over every field $k$.
\end{enumerate}
\end{theorem}

Part (ii) is classical when $k=\ks$: normalising $r+1$ of the points to the standard projective
frame is the chart underlying the normalised coordinates of Dolgachev and Ortland \cite{DO}, and for
$r=2$ it is the cross-ratio parametrisation of $M_{0,n}$.

The proof is the two lemmas below: the first replaces $M_E$ by a slice, the second recognises the
slice as a rational variety.  For an $E$ with fewer than $r+1$ split factors Theorem
\ref{thm:index}(iii) still gives stable $k$-rationality whenever $\gcd(r,\delta)=1$.

The case $n=r+1$ is to be read directly, $E''$ then having degree $0$ and so not being an \'etale
algebra in the usual sense.  There $E\cong k^{\,r+1}$, and $r+1$ points of $\bbP^{r-1}$ in general
position form a projective frame, unique up to a unique element of $\PGL_r$; hence $\cU$ below is a
single $\PGL_r$-orbit and $M_E=\Spec k$, in agreement with $n(r-1)-(r^2-1)=0$.  In the argument
that follows this is the convention $\Res_{E''/k}\bbP^{r-1}_{E''}=\Spec k$ for $E''=0$, and the
reader may assume $n>r+1$ throughout.

Keep $r\ge2$ and $E\cong k^{\,r+1}\times E''$ as above, and write a point of
$X_E=\Res_{E/k}\bbP^{r-1}_E$ as $(x_0,x_1,\dots,x_r;y)$, the $x_i\in\bbP^{r-1}$ being the
coordinates at the $r+1$ split factors and $y$ a point of $\Res_{E''/k}\bbP^{r-1}_{E''}$.  Let
$\cU\subseteq X_E$ be the locus where no $r$ of $x_0,\dots,x_r$ lie in a hyperplane, that is, where
the $r\times r$ minors of the matrix of homogeneous coordinates of $x_0,\dots,x_r$ all survive; this
is an open condition, invariant under $\PGL_r$ and defined over the prime field, and $\cU\ne\emptyset$
because it contains the standard frame.  Inside $\cU$ put
\[
\Sigma\;:=\;\bigl\{(x_\bullet;y)\in\cU\ :\ x_i=[e_i]\ (1\le i\le r),\
x_0=[e_1+\dots+e_r]\bigr\},
\]
a closed subscheme, again defined over the prime field.

\begin{lemma}[The frame slice]\label{lem:frame}
Every $\PGL_r$-orbit in $\cU$ meets $\Sigma$ in exactly one point, and the projection
$(x_\bullet;y)\mapsto y$ is an isomorphism
$\Sigma\xrightarrow{\;\sim\;}\Res_{E''/k}\bbP^{r-1}_{E''}$.  Consequently
\[
M_E\;\sim_k\;\Res_{E''/k}\bbP^{r-1}_{E''}.
\]
\end{lemma}

\begin{proof}
The $r+1$ points of a point of $\cU$ form a projective frame, and $\PGL_r$ acts simply transitively
on frames: lift $x_1,\dots,x_r$ to a basis $v_1,\dots,v_r$ of $k^r$, write
$x_0=[\sum_i\lambda_iv_i]$ with all $\lambda_i\ne0$ by the general position hypothesis, and observe
that $v_i\mapsto\lambda_i^{-1}e_i$ is the unique linear map, up to a scalar, carrying the frame to
the standard one.  Hence each orbit in $\cU$ meets $\Sigma$, and in one point only, the stabiliser
of the standard frame in $\PGL_r$ being trivial.  Since $\PGL_r$ acts diagonally, an element is
determined by its effect on the $x_i$ alone, so no condition is imposed on $y$ and the projection is
an isomorphism onto $\Res_{E''/k}\bbP^{r-1}_{E''}$.  Finally $\cU$ is a dense open subscheme of the
irreducible $X_E$ and $X^{s}_E$ is open and nonempty by $(\star)$, so the two meet; the birational
identification descends to the GIT quotient, whose function field is $k(X_E)^{\PGL_r}$ by $(\star)$.
\end{proof}

\begin{lemma}[Weil restrictions of projective space]\label{lem:weilproj}
Let $F$ be a finite \'etale $k$-algebra of degree $s$ and $r\ge2$.  Then
$\Res_{F/k}\bbP^{r-1}_F$ contains a dense open subscheme isomorphic to $\bbA^{\,s(r-1)}_k$; in
particular it is $k$-rational of dimension $s(r-1)$.
\end{lemma}

\begin{proof}
The standard chart $\bbA^{r-1}\subset\bbP^{r-1}$ is a dense open immersion defined over the prime
field.  Weil restriction along a finite \'etale algebra carries dense open immersions to dense open
immersions \cite[\S7.6, Prop.~2]{BLR}, so $\Res_{F/k}\bbA^{r-1}_F$ is dense and open in
$\Res_{F/k}\bbP^{r-1}_F$, and a choice of $k$-basis of $F$ identifies it with $\bbA^{(r-1)s}_k$ by
Lemma \ref{lem:weilres}(v).  The dimension is Lemma \ref{lem:weilres}(vi).
\end{proof}

\begin{proof}[Proof of Theorem \ref{thm:m1rational}]
By Lemma \ref{lem:frame}, $M_E$ is birational over $k$ to $\Res_{E''/k}\bbP^{r-1}_{E''}$.  Lemma
\ref{lem:weilproj} applied to $F=E''$, of degree $s=n-r-1$, then makes $M_E$ birational to
$\bbA^{(n-r-1)(r-1)}_k$, and $(n-r-1)(r-1)=n(r-1)-(r^2-1)$, which is (i).  Part (ii) is the case
$E=k^n$, where $E''\cong k^{\,n-r-1}$.
\end{proof}

\section{The case of a rational function field $k=t(x)$}\label{sec:funcfield}

In this section $t$ is a field, $x$ a variable, and
\[
k\;=\;t(x),
\]
the rational function field, i.e.\ the function field of $\bbP^1_t$.  The letter $t$ denotes the base
field throughout this section only. Everything proved above applies,
since $k$ is a field and is infinite; the point of specialising is that over $t(x)$ the set of twists
can be \emph{described} into an
arithmetic part over $t$ and a geometric part on $\bbP^1_t$.  

\subsection{Notation}\label{sub:ffnotation}
Write $\bbP^1_{t,(1)}$ for the set of closed points of $\bbP^1_t$ and, for
$P\in\bbP^1_{t,(1)}$, $t(P)$ for its residue field, a finite extension of $t$.  For $t$ perfect,
Faddeev's exact sequence \cite[Thm.~6.4.5]{GS} reads
\begin{equation}\label{eq:faddeev}
0\longrightarrow\Br(t)\longrightarrow\Br\bigl(t(x)\bigr)
\stackrel{(\partial_P)}{\longrightarrow}\bigoplus_{P\in\bbA^1_{t,(1)}}H^1\bigl(t(P),\mathbb Q/\bbZ\bigr)
\stackrel{\sum\mathrm{cor}}{\longrightarrow}H^1\bigl(t,\mathbb Q/\bbZ\bigr)\longrightarrow0,
\end{equation}
where the first map is the base change along $t\subseteq t(x)$ --- injective, so that we may speak of
the \emph{constant part} $\beta_0\in\Br(t)$ of a class $\beta\in\Br(t(x))$ --- and $\partial_P$ is the
residue at $P$.  We call $\beta$ \emph{unramified} if all its residues vanish.

\subsection{Splitting a twist into a quiver part and an inner part}\label{sub:ffsplit}
We first record, over an arbitrary field, how the two kinds of twist of \S\ref{sec:twist} sit
together; this is the statement which specialises well to $t(x)$.  Recall
$\sA=\Gbar_{Q,d}\rtimes\Aut(Q,d,\theta)$ and put $\Gamma:=\Aut(Q,d,\theta)$.

\begin{proposition}\label{prop:twistsplit}
Let $k$ be any field.  Then:
\begin{enumerate}
\item[(i)] the projection $\sA\to\Gamma$ induces a \emph{surjection} of pointed sets
\[
H^1(k,\sA)\longrightarrow H^1(k,\Gamma),
\]
split by the inclusion $\Gamma\hookrightarrow\sA$; the image of a twist $c$ is the class $\rho=\rho(c)$
of the induced $\Gal$-action on the quiver;
\item[(ii)] for $\rho\in H^1(k,\Gamma)$ with vertex orbits $O_1,\dots,O_\nu$, \'etale algebras $E_j$
of degrees $e_j=|O_j|$ and vertex dimensions $d_{O_j}$, the connecting map
$H^1\bigl(k,{}^{\rho}\Gbar_{Q,d}\bigr)\to H^2(k,\Delta)=\Br(k)$ of \eqref{eq:centralext}, formed for
${}^{\rho}G_{Q,d}$, is injective, and
\begin{equation}\label{eq:innertwists}
H^1\bigl(k,{}^{\rho}\Gbar_{Q,d}\bigr)\;\cong\;
\bigl\{\beta\in\Br(k)\ :\ \ind\bigl(\beta_{E_j}\bigr)\mid d_{O_j}\ \text{ for } j=1,\dots,\nu\bigr\};
\end{equation}
\end{enumerate}
\end{proposition}

\begin{proof}
(i) The extension $1\to\Gbar_{Q,d}\to\sA\to\Gamma\to1$ is split by construction, and a splitting
induces a section of the map on $H^1$; the rest is the standard exact sequence of pointed sets
\cite[\S I.5.5]{Se2}.

(ii) Reading \eqref{eq:twistedgroup} of \S\ref{sub:descent} for a pure quiver twist, where each
$\cA_j$ is split, the twisted group is
\[
{}^{\rho}G_{Q,d}\;=\;\prod_{j=1}^{\nu}\Res_{E_j/k}\GL_{d_{O_j},E_j},
\qquad {}^{\rho}\Gbar_{Q,d}={}^{\rho}G_{Q,d}/\Delta,
\]
so that $H^1\bigl(k,{}^{\rho}G_{Q,d}\bigr)=\{1\}$ by Lemma \ref{lem:shapiro} and Hilbert's Theorem
90.  Injectivity of the connecting map follows, through \eqref{eq:centralext} for
${}^{\rho}G_{Q,d}$, as in the proof of Proposition \ref{prop:quiverstable}.  That the divisibilities
are necessary is Lemma \ref{lem:brauercompare}(ii) applied to $\mathrm{pr}_j$, with $k$ in place
of $K$ throughout.  Conversely, let $\beta$ satisfy
them and fix a cocycle $\lambda\in Z^2(\Gal,\ks^{\times})$ representing it.  It is not enough here
to choose algebras $A_j$ of degree $d_{O_j}$ with $[A_j]=\beta_{E_j}$: the restriction map
$\Br(k)\to\prod_j\Br(E_j)$ need not be injective, so agreement of the restrictions does not by
itself pin down the connecting image, and one argues at the level of cochains.  Let
$\iota_j:\Gm\to\Res_{E_j/k}\Gm$ be the unit of adjunction, so that under the Shapiro isomorphism
$H^2\bigl(k,\Res_{E_j/k}\Gm\bigr)=\Br(E_j)$ of Lemma \ref{lem:shapiro} the cocycle
$\iota_j\circ\lambda$ represents $\beta_{E_j}$.  Since $\ind(\beta_{E_j})\mid d_{O_j}$, the class
$\beta_{E_j}$ lies in the image of
\[
\delta_j:\ H^1\bigl(k,\Res_{E_j/k}\PGL_{d_{O_j},E_j}\bigr)\longrightarrow
H^2\bigl(k,\Res_{E_j/k}\Gm\bigr)=\Br(E_j),
\]
so there is a $1$-cochain $v^{(j)}$ on $\Gal$ with values in
$\bigl(\Res_{E_j/k}\GL_{d_{O_j},E_j}\bigr)(\ks)$ whose coboundary is a $2$-cocycle representing
$\beta_{E_j}$.  Multiplying $v^{(j)}$ by a $1$-cochain with values in
$\bigl(\Res_{E_j/k}\Gm\bigr)(\ks)$ alters that coboundary by an arbitrary coboundary, so $v^{(j)}$
may be chosen with $\partial v^{(j)}=\iota_j\circ\lambda$ on the nose.  The tuple
$v=(v^{(j)})_j$ is then a $1$-cochain with values in ${}^{\rho}G_{Q,d}(\ks)$ whose coboundary is
the image of $\lambda$ under the diagonal $\Delta=\Gm\hookrightarrow{}^{\rho}G_{Q,d}$; its image in
${}^{\rho}\Gbar_{Q,d}(\ks)$ is therefore a cocycle, and the class it defines has connecting image
exactly $[\lambda]=\beta$.

\end{proof}

\subsection{The quiver part over $t(x)$: branched covers of $\bbP^1_t$}\label{sub:ffquiver}
We next describe $H^1(t(x),\Gamma)$ for the finite constant group $\Gamma=\Aut(Q,d,\theta)$.

\begin{theorem}\label{thm:ffquiver}
Let $\Gamma$ be a finite group, regarded as a constant $k$-group, and $k=t(x)$.  Then:
\begin{enumerate}
\item[(i)] $H^1(t(x),\Gamma)$ is the set of isomorphism classes of $\Gamma$-torsors over
$\Spec t(x)$, i.e.\ of $\Gamma$-covers of $\bbP^1_t$ branched over a finite set
$S\subset\bbP^1_{t,(1)}$; equivalently, of continuous homomorphisms
$\pi_1^{\text{\'et}}\bigl(\bbP^1_t\setminus S\bigr)\to\Gamma$ up to conjugacy, for varying finite
$S$;
\item[(ii)] the base change map $H^1(t,\Gamma)\to H^1(t(x),\Gamma)$ is injective, and its image is
exactly the set of classes unramified at every closed point of $\bbP^1_t$;
\item[(iii)] if $t$ is algebraically closed of characteristic zero and $S=\{P_1,\dots,P_s\}$, the
classes with branch locus contained in $S$ are the tuples $(\gamma_1,\dots,\gamma_s)\in\Gamma^s$ with
$\gamma_1\cdots\gamma_s=1$, modulo simultaneous conjugacy, $\gamma_i$ being the local monodromy at
$P_i$; in particular the unramified classes are the trivial one, in accordance with (ii);
\end{enumerate}
\end{theorem}

\begin{proof}
(i) A $\Gamma$-torsor over $t(x)$ is a $\Gamma$-Galois \'etale algebra, i.e.\ the generic fibre of a
$\Gamma$-cover of $\bbP^1_t$; it is \'etale over the complement of a finite set $S$, by spreading
out, and the translation into $\pi_1$ is the Galois correspondence for the \'etale fundamental group
\cite{SGA1}.

(ii) Injectivity: an \'etale $t$-algebra $E$ with $\Gamma$-action becomes trivial over $t(x)$ only if
each of its field factors $L$ satisfies $L\otimes_tt(x)\cong t(x)^{[L:t]}$, which forces $L=t$.  For
the image: a class unramified at every closed point extends to a $\Gamma$-torsor over all of
$\bbP^1_t$, by purity for finite \'etale covers of a smooth curve; its base change to $\bar t$ is a
$\Gamma$-torsor over $\bbP^1_{\bar t}$, hence trivial because
$\pi_1^{\text{\'et}}(\bbP^1_{\bar t})=1$ in every characteristic \cite{SGA1}.  A torsor which is
geometrically trivial over the proper, geometrically connected $\bbP^1_t$ is the base change of a
torsor over $t$, namely of its fibre at any $t$-point.  Conversely a constant class is clearly
unramified.

(iii) is the standard structure of the \'etale fundamental group of a punctured line
\cite{SGA1}: in characteristic zero, $\pi_1(\bbP^1_{\bar t}\setminus S)$ is free profinite of rank
$s-1$ on generators $\gamma_1,\dots,\gamma_s$ subject to $\gamma_1\cdots\gamma_s=1$.
\end{proof}

\subsection{Main theorems over $k=t(x)$}\label{sub:ffmain}
The field $t(x)$ is infinite, so Theorem \ref{thmA} applies in full, and over $t(x)$ its conclusion
has a geometric reading.

\begin{corollary}\label{cor:ffsections}
Let $k=t(x)$, let $(Q,d,\theta)$ have nonempty semistable locus, and let $c$ be any twist, with
associated pair $(\rho,\beta)$ as in Proposition \ref{prop:twistsplit}(i),(ii).  Then:
\begin{enumerate}
\item[(i)] $\Rep_c\cong\bbA^N_{t(x)}$ and $M_c$ is $t(x)$-unirational, with $M_c\bigl(t(x)\bigr)$
Zariski dense in $M_c$;
\item[(ii)] equivalently, spreading out over $\bbP^1_t$: for a model $\cM\to U$ of $M_c$ over a dense
open $U\subseteq\bbP^1_t$, the rational sections of $\cM\to U$ are Zariski dense in $\cM$, and in
particular there is at least one;
\item[(iii)] the generic class $\alpha$ satisfies $\per[\cA_\alpha]\mid g=\gcd_j(e_jd_{O_j})$, with
the index in place of the period when $c$ is a pure quiver twist, and if
$g=1$ then $M_c$ is stably $t(x)$-rational.
\end{enumerate}
\end{corollary}

\begin{proof}
(i) is Theorem \ref{thm:quiverunirat}, since $t(x)$ is infinite.  (ii) A $t(x)$-point of $M_c$ extends to a section of $\cM$ over some dense open subset of $U$,
which subset depends on the point, so what it gives is a rational section of $\cM\to U$;
conversely every rational section restricts to a $t(x)$-point of the generic fibre $M_c$.  Density
of $k$-points therefore translates into density, in $\cM$, of the union of the images of the
rational sections --- not of the sections defined over any one fixed open subset.  (iii) is Propositions \ref{prop:quiverindex} and \ref{prop:quiverstable}.
\end{proof}

\subsection{The subspace quiver over $t(x)$}\label{sub:ffsubspace}
Specialising further to $d=(m,\dots,m;r)$ makes the dictionary concrete.  Here $\Gamma=S_n$ and a
quiver twist over $t(x)$ is a degree $n$ \'etale $t(x)$-algebra $E$, that is, a degree $n$ cover
\[
\pi:\;C\;\longrightarrow\;\bbP^1_t,\qquad C=C_1\sqcup\cdots\sqcup C_s,\qquad
d_i=\deg\bigl(C_i\to\bbP^1_t\bigr),
\]
with $C_i$ irreducible and $\sum_id_i=n$; the $L_i$ of \S\ref{sec:grass} are the function fields
$t(C_i)$, and $\delta=\gcd_id_i$.  Thus the forms of $M(m,r,n)$ over $t(x)$ are indexed by covers of
the line, with the moduli interpretation: $M_E$ parametrises configurations of $m$-planes in
$V\otimes t(x)$ indexed by the fibre of $\pi$ over the generic point of $\bbP^1_t$.

\begin{corollary}\label{cor:ffsubspace}
Let $k=t(x)$, let $\pi:C\to\bbP^1_t$ be as above, and assume $(\star)$.  Then:
\begin{enumerate}
\item[(i)] $X_E=\Res_{E/k}\Gr(m,r)_E$ is $k$-rational, and $M_E$ is $k$-unirational with Zariski
dense $k$-points;
\item[(ii)] $\ind(A)\mid\gcd(r,m\delta)$ with $\delta=\gcd_i\deg(C_i\to\bbP^1_t)$, so if
$\gcd(r,m\delta)=1$ --- for instance if $\pi$ has a section, i.e.\ some $C_i\to\bbP^1_t$ is an
isomorphism, and $\gcd(r,m)=1$ --- then $M_E$ is stably $k$-rational.
\end{enumerate}
\end{corollary}

\begin{proof}
(i) and (ii) are Theorems \ref{thm:XErational} and \ref{thm:index}, the
translation of the \'etale algebra into the cover being the definition.  For (ii), a section of
$\pi$ gives a factor $L_i=t(x)$, i.e.\ $d_i=1$, so $\delta=1$.
\end{proof}

For $m=1$ the $k$-points have a concrete reading.  Since $E=\prod_it(C_i)$,
\[
X_E(k)\;=\;\bbP^{r-1}(E)\;=\;\prod_i\bbP^{r-1}\bigl(t(C_i)\bigr),
\]
so a $k$-point of $X_E$ is a rational map $C\dashrightarrow\bbP^{r-1}_t$ over $t$, given on the
component $C_i$ by a point of $\bbP^{r-1}$ with coordinates in $t(C_i)$.  Restricting it to the generic fibre of $\pi$, the
$n$-point $k$-scheme $\Spec E$, and passing to $\ks$ gives, by Lemma \ref{lem:weilres}(iv),
\[
X_E(\ks)\;=\;\bbP^{r-1}\bigl(E\otimes_k\ks\bigr)\;=\!\!\prod_{\sigma\in\Hom_k(E,\ks)}\!\!\bbP^{r-1}(\ks),
\qquad
\tau\cdot(y_\sigma)_\sigma=\bigl(\tau y_{\tau^{-1}\sigma}\bigr)_\sigma\quad(\tau\in\Gal),
\]
a configuration of $n$ points of $\bbP^{r-1}$ permuted exactly as the monodromy of $\pi$ permutes
the embeddings of $E$.  For the split cover $C=\bbP^1_t\sqcup\dots\sqcup\bbP^1_t$ one has $E=k^n$ and
$X_E=(\bbP^{r-1}_k)^n$, with
\[
X_E(k)\;=\;\bbP^{r-1}(k)^{n}\;=\;\bigl\{\,n\text{-tuples of rational maps }
\bbP^1_t\dashrightarrow\bbP^{r-1}_t\,\bigr\}.
\]
\section{A Hurwitz space for the quiver twists}\label{sec:hurwitz}
Throughout this section $k=t(x)$ and $\Gamma=\Aut(Q,d,\theta)$, as in \S\ref{sec:funcfield}.  The
stability parameter is fixed throughout, and for the subspace quiver it is the symmetric choice
\eqref{eq:dsubspace}.

\subsection{The Hurwitz space}\label{sub:hurwitzspace}
By Theorem \ref{thm:ffquiver} a quiver twist $\rho\in H^1\bigl(t(x),\Gamma\bigr)$ is a $\Gamma$-cover
\[
f:C\longrightarrow\bbP^1_t
\]
branched over a finite set $S=\{P_1,\dots,P_s\}\subset\bbP^1_{t,(1)}$, and Hurwitz spaces are the
standard parameter spaces for such covers \cite{FV,RW}.  Fix $s\ge0$ and an \emph{unordered} $s$-tuple, that
is a multiset, $\mathbf C=\{C_1,\dots,C_s\}$ of nontrivial conjugacy classes of $\Gamma$, and let
$\cH_{\Gamma,\mathbf C}$ be the Hurwitz space of $\Gamma$-covers of $\bbP^1$ branched at $s$ points
whose local monodromies realise $\mathbf C$, each class once.  For $t$ algebraically closed of
characteristic zero, Theorem \ref{thm:ffquiver}(iii) identifies the fibre of
\[
\cH_{\Gamma,\mathbf C}\longrightarrow \cU_s:=
\bigl\{\text{$s$-element subsets of }\bbP^1\bigr\}
\]
over a configuration $S$ with the Nielsen class
\[
\mathrm{Ni}(\Gamma,\mathbf C)\;=\;
\bigl\{(\gamma_1,\dots,\gamma_s)\in\Gamma^s\ :\ \gamma_1\cdots\gamma_s=1,\
\langle\gamma_1,\dots,\gamma_s\rangle=\Gamma,\
\{\,\overline{\gamma_1},\dots,\overline{\gamma_s}\,\}=\mathbf C\bigr\},
\]
modulo simultaneous conjugacy, $\overline\gamma$ being the conjugacy class of $\gamma$ and the last
condition an equality of multisets.  The generation condition selects the connected covers; a class
whose monodromy image is a proper subgroup $\Gamma'\subsetneq\Gamma$ is parametrised by
$\cH_{\Gamma',\mathbf C'}$ instead, so that
\[
H^1\bigl(t(x),\Gamma\bigr)\;=\;\bigcup_{\Gamma'\subseteq\Gamma}\ \bigcup_{\mathbf C'}\
\im\Bigl(\cH_{\Gamma',\mathbf C'}\longrightarrow H^1\bigl(t(x),\Gamma\bigr)\Bigr),
\]
the unions being over the conjugacy classes of subgroups $\Gamma'$ of $\Gamma$ and over the branch
data for $\Gamma'$.  When $Z(\Gamma)=1$ the covers carry no automorphisms over their base and
$\cH_{\Gamma,\mathbf C}$ is a fine moduli space, finite \'etale over $\cU_s$, so that its
irreducible components correspond to the orbits of the braid group $\pi_1(\cU_s)$ on
$\mathrm{Ni}(\Gamma,\mathbf C)$ \cite{FV}; for $Z(\Gamma)\ne1$ the same holds for the Hurwitz stack,
and the statements below are to be read there.

\subsection{A family of twisted quiver moduli over it}\label{sub:hurwitzfamily}
A point $h\in\cH_{\Gamma,\mathbf C}$ gives a cover $C_h\to\bbP^1_t$, hence a quiver twist
$\rho_h\in H^1(t(x),\Gamma)$, hence a $k$-form $M_{\rho_h}$ of $\cM^{\theta\text{-}ss}_{Q,d}$.  It is
natural to ask for a family
\[
\cM\longrightarrow\cH_{\Gamma,\mathbf C},\qquad \cM_h\;=\;M_{\rho_h},
\]
assembled from the universal cover over $\bbP^1_t\times\cH_{\Gamma,\mathbf C}$.  Three points
would have to be addressed: the descent of the construction $\rho\mapsto M_\rho$ in families; the
automorphisms of the covers, which make $\cH_{\Gamma,\mathbf C}$ a fine moduli space only for
$Z(\Gamma)=1$; and the gap between the field of moduli and a field of definition of a cover, which
is what decides whether a $t$-point of $\cH_{\Gamma,\mathbf C}$ really yields a twist over $t(x)$.

\subsection{The subspace quiver}\label{sub:hurwitzsubspace}
For the $n$-subspace quiver with $d=(m,\dots,m;r)$ one has $\Gamma=S_n$ by Example
\ref{ex:families}(a), so a quiver twist is a degree $n$ \'etale algebra $E$ over $t(x)$,
equivalently a degree $n$ cover
\[
\pi:C\longrightarrow\bbP^1_t ,
\]
not necessarily Galois, and $\cH_{n,\mathbf C}$ denotes the Hurwitz space of degree $n$ covers
with prescribed branch cycle data and prescribed \emph{transitive} monodromy group $G\subseteq S_n$,
so that $C$ is connected; an intransitive monodromy gives a disjoint union of connected covers of
smaller degree, parametrised by the corresponding product of Hurwitz spaces.  By Proposition \ref{prop:weil} the twisted parameter space is
$X_E=\Res_{E/k}\Gr(m,r)_E$, whence a map
\begin{equation}\label{eq:hurwitzforms}
\mathrm{Hw}:\ \cH_{n,\mathbf C}\;\longrightarrow\;
\bigl\{\text{forms of }M(m,r,n)\text{ over }t(x)\bigr\},
\end{equation}
whose image consists of the forms carried by a \emph{pure quiver twist} with connected cover and
branch data $\mathbf C$, those with $\beta=0$ in Proposition \ref{prop:twistsplit}(i),(ii); the
remaining forms are reached only by pairing $\rho$ with a nonzero Brauer class
(\S\ref{sub:hurwitzbrauer}).

\subsection{Composing $\mathrm{Hw}$ with specialisation}\label{sub:hurwitzspecial}
This recovers the forms over $t$ itself.  Let $P\in\bbP^1_t(t)$ be a $t$-rational point outside the branch locus, say $x=0$; such a $P$ exists
whenever $\#\bbP^1(t)>\#S$, in particular for every infinite $t$.  A cover $\pi:C\to\bbP^1_t$
unramified at $P$ has fibre $E_P:=\pi^{-1}(P)$, a degree $n$ \'etale $t$-algebra, and $E\mapsto E_P$
is the specialisation map
\[
\mathrm{sp}_P:\ H^1\bigl(t(x),S_n\bigr)^{\mathrm{ur}\ \text{at}\ P}\longrightarrow H^1(t,S_n).
\]
Write $\cH^{\,P}_{n,\mathbf C}\subseteq\cH_{n,\mathbf C}$ for the open locus of covers unramified
at $P$, and let
\[
\mathrm{sp}_P\circ\mathrm{Hw}:\ \cH^{\,P}_{n,\mathbf C}\;\longrightarrow\;
\bigl\{\text{forms of }M(m,r,n)\text{ over }t\bigr\}
\]
be the composite of \eqref{eq:hurwitzforms} with specialisation.

\begin{proposition}\label{prop:hurwitzspec}
Let $\pi:C\to\bbP^1_t$ be a degree $n$ cover unramified at $P$, with generic fibre the \'etale
$t(x)$-algebra $E$ and fibre $E_P=\pi^{-1}(P)$ at $P$.  Then:
\begin{enumerate}
\item[(i)] for a model $\cM\to U$ of $M_E$ over a dense open $U\ni P$ the fibre is
$\cM_P\cong M_{E_P}$; equivalently $(\mathrm{sp}_P\circ\mathrm{Hw})(h)=M_{E_P}$ for the point
$h\in\cH^{\,P}_{n,\mathbf C}$ corresponding to $\pi$;
\item[(ii)] $\mathrm{sp}_P$ is a retraction of the injection $H^1(t,S_n)\hookrightarrow
H^1(t(x),S_n)$ of Theorem \ref{thm:ffquiver}(ii); in particular it is surjective, and every
$t$-form of $M(m,r,n)$ of pure quiver type is the specialisation at $P$ of a class unramified at
$P$, namely of the constant cover attached to its own \'etale algebra.
\end{enumerate}
\end{proposition}

\begin{proof}
(i) For a model $\cC\to U$ of the cover, the twisted parameter space $X_E$ of Proposition
\ref{prop:weil} spreads out to $\Res_{\cC/U}\Gr(m,r)$.  Weil restriction along a finite \'etale
morphism commutes with base change, so the fibre at $P$ is $X_{E_P}$, and after shrinking $U$ the
same holds for the quotients.

(ii) The constant covers $\bbP^1_t\times_t\Spec E_0$ are the unramified classes of Theorem
\ref{thm:ffquiver}(ii), and $\mathrm{sp}_P\bigl(E_0\otimes_tt(x)\bigr)=E_0$ because $t(P)=t$.
\end{proof}

The surjectivity in (ii) is a statement about $H^1\bigl(t(x),S_n\bigr)$, hence about the union of
the loci $\cH^{\,P}_{n,\mathbf C}$ over all branch data $\mathbf C$ and all transitive monodromy
groups, together with the disconnected covers.

\begin{remark}[Galois closures and degree $n$ covers]\label{rem:galclosure}
The cover $\pi$ of \S\ref{sub:hurwitzsubspace} is not the cover of \S\ref{sub:hurwitzspace}, which
for $\Gamma=S_n$ would be $S_n$-Galois of degree $n!$: a connected $\pi$ with monodromy group $G$
has Galois closure $D\to\bbP^1_t$, a connected $G$-Galois cover, with
\begin{equation}\label{eq:galclosure}
C\;=\;D/H,\qquad H\;=\;\mathrm{Stab}_G(1)\subseteq G,\qquad E\;=\;t(C)\;=\;t(D)^{H},
\end{equation}
so that $\cH_{n,\mathbf C}$ is $\cH_{G,\mathbf C}$ of \S\ref{sub:hurwitzspace} for the transitive
subgroups $G\subseteq S_n$ together with the point stabiliser $H$.
\end{remark}

\subsection{Approximation of the inner part}\label{sub:hurwitzbrauer}
A twist over $t(x)$ is a pair $(\rho,\beta)$ by Proposition \ref{prop:twistsplit}(i),(ii), and
$\cH_{\Gamma,\mathbf C}$ sees $\rho$ alone.  Assume $t$ perfect, so that Faddeev's sequence
\eqref{eq:faddeev} is available; it governs the inner part, but as an exact sequence and not as a
splitting.  A class $\beta$ has residues $\partial_P\beta\in H^1\bigl(t(P),\mathbb Q/\bbZ\bigr)$,
almost all zero and subject to the reciprocity relation $\sum_P\mathrm{cor}\,\partial_P\beta=0$;
conversely, for a collection of residues satisfying that relation the classes realising it form a
torsor under $\Br(t)$, so that a constant part $\beta_0\in\Br(t)$ is pinned down only by a choice
of lift and the residues alone do not decompose $\beta$ canonically.  The admissibility conditions
$\ind(\beta_{E_j})\mid d_{O_j}$ are conditions on the resulting global class.  A space
parametrising all forms would therefore have to carry this data as well.

\begin{question}\label{q:hurwitz}
Is there a moduli space, or stack, $\cH_{Q,d,\theta}$ whose points are the pairs
\[
\bigl(\text{a branched $\Gamma$-cover of }\bbP^1_t,\ \text{an admissible Brauer class}\bigr)
\]
above, carrying a universal family of twisted quiver moduli spaces?  If so:
what are its irreducible components --- by \S\ref{sub:hurwitzspace} the quiver part contributes the
braid orbits on Nielsen classes, and the inner part the residue data of \S\ref{sub:hurwitzbrauer} ---
is it rational, and how does $M_c$ degenerate as the branch points collide?  Such a space would
combine the Hurwitz description of the quiver twists with the index and period bounds of
\S\ref{sub:brauerclass}.
\end{question}

\appendix

\section{Weil restrictions and examples}\label{sec:appendix}
This appendix collects two tools used throughout the body of the paper: the Weil restriction along a
finite \'etale algebra, and Galois descent written out in explicit coordinates, the latter with
worked examples.

\subsection{Weil restriction}\label{sub:weilrestriction}

\begin{definition}[Weil restriction]\label{def:weilres}
Let $E$ be a finite \'etale $k$-algebra of degree $n$ and $Z$ a quasi-projective $E$-scheme.  The
\emph{Weil restriction} $\Res_{E/k}Z$ is the $k$-scheme representing the functor
\[
T\;\longmapsto\;Z\bigl(T\times_{\Spec k}\Spec E\bigr)\;=\;\Hom_E\bigl(T\otimes_kE,\;Z\bigr)
\]
on $k$-schemes; it exists and is quasi-projective \cite[\S7.6]{BLR}.
\end{definition}

\begin{lemma}\cite[\S7.6]{BLR}[Properties of Weil restriction]\label{lem:weilres}
Let $E$ be a finite \'etale $k$-algebra of degree $n$ with field factors $E_1,\dots,E_\nu$, and let
$Z$ be a quasi-projective $E$-scheme.  Then:
\begin{enumerate}
\item[(i)] \emph{(adjunction)} functorially in $T$,
\[
\Hom_k\bigl(T,\Res_{E/k}Z\bigr)\;=\;\Hom_E\bigl(T\otimes_kE,\,Z\bigr);
\]
in particular $\bigl(\Res_{E/k}Z\bigr)(k)=Z(E)$, and the unit of adjunction gives a canonical
$k$-morphism $Z_0\to\Res_{E/k}(Z_0\otimes_kE)$ for a $k$-scheme $Z_0$;
\item[(ii)] \emph{(products)} $\Res_{E/k}$ commutes with finite products, and
$\Res_{E/k}Z=\prod_{j}\Res_{E_j/k}Z_{E_j}$;
\item[(iii)] \emph{(immersions)} $\Res_{E/k}$ carries open (resply closed) immersions to open (resply closed) immersions, and dense open immersions to dense open immersions
\cite[\S7.6, Prop.~2]{BLR};
\item[(iv)] \emph{(base change)} $\ks\otimes_kE\cong\ks^{\,n}$, and
\[
\bigl(\Res_{E/k}Z\bigr)\times_k\ks\;\cong\;\prod_{\sigma\in\Hom_k(E,\ks)}\bigl({}^{\sigma}Z\bigr)_{\ks},
\]
the $n$ factors being permuted by $\Gal$ exactly as it permutes $\Hom_k(E,\ks)$;
\item[(v)] \emph{(affine space)} a choice of $k$-basis $\xi_1,\dots,\xi_n$ of $E$ gives
$\Res_{E/k}\bbA^{N}_E\cong\bbA^{Nn}_k$, the isomorphism being the expansion
$z_\iota=\sum_{\kappa=1}^{n}y_{\iota\kappa}\xi_\kappa$ of each coordinate in that basis; moreover
$\Res_{E/k}\Gm$ is the complement in $\bbA^n_k$ of the norm hypersurface $\{N_{E/k}=0\}$, and
$\Res_{E/k}\GL_{s,E}$ is the unit group of the $k$-algebra $\Mat_s(E)$;
\item[(vi)] \emph{(dimension)} $\dim_k\Res_{E/k}Z=n\cdot\dim_EZ$.
\end{enumerate}
\end{lemma}

\begin{lemma}[Weil restriction of a linearised representation]\label{lem:weilequiv}
Let a linear algebraic $k$-group $G$ act $k$-linearly on a finite-dimensional $k$-vector space $W$,
linearised by a character $\chi$, let $F$ be a finite \'etale $k$-algebra of degree $\ell$, and let
$G$ act on $\Res_{F/k}\bigl(W\otimes_kF\bigr)=W\otimes_kF$ through $W$ alone.  Then a $k$-basis of
$F$ gives a $G$-equivariant isomorphism $\Res_{F/k}\bigl(W\otimes_kF\bigr)\cong W^{\oplus\ell}$, and
hence an isomorphism of linearised GIT quotients over $k$.
\end{lemma}

\begin{proof}
As a $k$-vector space $F\cong k^{\ell}$, so $W\otimes_kF\cong W^{\oplus\ell}$ as in Lemma
\ref{lem:weilres}(v); the action is through $W$ alone, hence diagonal, and $\chi$ is untouched.
\end{proof}

\begin{lemma}\cite[Ch.~I, Prop.~10]{Se2}[Shapiro]\label{lem:shapiro}
Let $E$ be a finite \'etale $k$-algebra and $H$ an affine $E$-group scheme.  Then for every $i\ge0$
with $H$ commutative, and for $i\le1$ in general,
\[
H^i\bigl(k,\Res_{E/k}H\bigr)\;\cong\;H^i(E,H)\;=\;\prod_{j}H^i(E_j,H_{E_j}),
\]
the product being over the field factors $E_j$ of $E$.  In particular
$H^1\bigl(k,\Res_{E/k}\GL_1(\cA)\bigr)=\{1\}$ for any central simple $E$-algebra $\cA$ --- in
particular for $\cA=\Mat_s(E)$, giving $H^1(k,\Res_{E/k}\GL_{s,E})=\{1\}$ --- and
$H^2\bigl(k,\Res_{E/k}\Gm\bigr)\cong\Br(E)=\prod_j\Br(E_j)$.
\end{lemma}

\subsection{Galois descent in explicit coordinates}\label{sub:galoisdescent}
Standard Galois descent is used throughout --- in \S\ref{sub:descent} to produce $\Rep_c$ and $G_c$,
in Lemma \ref{lem:repaffine} to recognise $\Rep_c$ as an affine space, and in
\S\ref{sub:brauerclass} to produce the Azumaya algebras.  

Throughout this subsection $\Gal$ acts on $\ks[x_1,\dots,x_N]$ \emph{coefficientwise},
\[
\tau\Bigl(\sum_I a_Ix^{I}\Bigr)\;=\;\sum_I\tau(a_I)\,x^{I},
\]
so that $\ks[x]^{\Gal}=k[x]$ and $\tau(f)(\tau a)=\tau\bigl(f(a)\bigr)$ for $a\in\ks^N$.  Let
$c\in Z^1\bigl(\Gal,\GL_N(\ks)\bigr)$, so that $c_{\sigma\tau}=c_\sigma\,\sigma(c_\tau)$, and define
the \emph{twisted action} of $\Gal$ on points and on polynomials by
\begin{equation}\label{eq:twistedpoly}
\tau\ast_c a\;:=\;c_\tau\,\tau(a)\qquad(a\in\ks^{N}),\qquad\quad
\bigl(\tau\ast_cf\bigr)(x)\;:=\;\tau(f)\bigl(c_\tau^{-1}x\bigr).
\end{equation}
The cocycle condition says exactly that both are actions of $\Gal$, and both are semilinear: the
first satisfies $\tau\ast_c(\lambda a)=\tau(\lambda)(\tau\ast_ca)$, and the second is
$\ks$-semilinear in the coefficients.  They are compatible,
\begin{equation}\label{eq:twistcompat}
\tau\ast_c V(f)\;=\;V\bigl(\tau\ast_cf\bigr),
\end{equation}
since $(\tau\ast_cf)(c_\tau\tau a)=\tau(f)(\tau a)=\tau(f(a))$.  

\begin{proposition}[Descent in coordinates]\label{prop:descenteq}
Let $X=V(f_1,\dots,f_s)\subseteq\bbA^{N}_{\ks}$ be a closed subscheme, $f_\lambda\in\ks[x]$, with
ideal $I=(f_1,\dots,f_s)$, and let $c\in Z^1(\Gal,\GL_N(\ks))$.  Then:
\begin{enumerate}
\item[(i)] $X$ is stable under the twisted action $\ast_c$ if and only if $\tau\ast_cI\subseteq I$
for every $\tau\in\Gal$;
\item[(ii)] by Speiser's theorem $H^1\bigl(\Gal,\GL_N(\ks)\bigr)=\{1\}$ the cocycle is a coboundary:
there is $b\in\GL_N(\ks)$ with
\[
c_\tau\;=\;b\,\tau(b)^{-1}\qquad\text{for every }\tau\in\Gal ;
\]
\item[(iii)] with such a $b$, the substitution $x=by$ carries $I$ to the ideal
$J:=\bigl(g_1,\dots,g_s\bigr)$, $g_\lambda(y):=f_\lambda(by)$, and under hypothesis (i) the ideal $J$
is stable under the \emph{standard} coefficientwise action of $\Gal$ on $\ks[y]$;
\item[(iv)] consequently $J$ is generated by polynomials with coefficients in $k$, namely by
$J\cap k[y]$, and
\[
X_c\;:=\;V\bigl(J\cap k[y]\bigr)\;\subseteq\;\bbA^{N}_k
\]
is a $k$-variety with $X_c\times_k\ks\cong X$, the isomorphism being induced by $x=by$;
\item[(v)] its rational points are the twisted invariants: $b\cdot X_c(k)=X(\ks)^{\ast_c}$, and more
generally $b\cdot X_c(L)=X(\ks\otimes_kL)^{\ast_c}$ for every field extension $L/k$;
\item[(vi)] suppose moreover that $X$ is defined over $k$, that is, that $I$ is stable under the
standard coefficientwise action, so that $X_c$ is a $k$-form of $X$ in the sense of Definition
\ref{def:kform}.  Restricting the twisted action to $X$ sends $c$ to a cocycle with values in
$\Aut(X_{\ks})$, and $X_c$ is the $k$-form of $X$ attached to the resulting class
$[c]_X\in H^1\bigl(k,\Aut(X_{\ks})\bigr)$ under the classification following that definition;
accordingly $X_c\cong X_{c'}$ over $k$ if and only if $[c]_X=[c']_X$.  The ambient class of $c$
decides nothing here, $H^1\bigl(k,\GL_N(\ks)\bigr)$ being trivial by (ii): what the twisted
varieties remember of $c$ is only its image in $\Aut(X_{\ks})$.
\end{enumerate}
\end{proposition}

For $X\subseteq\bbP^{N}_{\ks}$ and $c$ valued in $\GL_{N+1}(\ks)$, Proposition
\ref{prop:descenteq} holds verbatim with the $f_\lambda$ homogeneous, as Example
\ref{ex:descquadric} illustrates.

\begin{example}[A quadratic twist of $\bbA^2$, and $\Res_{L/k}\bbA^1_L$]\label{ex:descA2}
Let $\mathrm{char}\,k\ne2$, $a\in k^{\times}$ a non-square, $L=k(\sqrt a)$ and let $\tau$ denote the
nontrivial element of $\Gal(L/k)$, inflated to $\Gal$.  Take $N=2$ and the cocycle
$c_\tau=\begin{pmatrix}0&1\\1&0\end{pmatrix}$, which is the $S_2$-twist by $L$ acting on
$\bbA^2=\bbA^1\times\bbA^1$ by exchanging the factors.  Then
\[
b=\begin{pmatrix}1&\sqrt a\\ 1&-\sqrt a\end{pmatrix}
\quad\text{satisfies}\quad b\,\tau(b)^{-1}=c_\tau ,
\]
and the substitution $(u,v)^{T}=b\,(s,t)^{T}$ reads $u=s+t\sqrt a$, $v=s-t\sqrt a$.  By Proposition
\ref{prop:descenteq}(v) the twisted invariants are $\{(w,\tau w):w\in L\}$, so the descended variety
is $\bbA^2_k$ with coordinates $s,t$: this is $\Res_{L/k}\bbA^1_L\cong\bbA^2_k$ of Lemma
\ref{lem:weilres}(v), with $b$ the basis $1,\sqrt a$ of $L$ written as a matrix.
\end{example}

\begin{example}[A quadratic twist of $\bbP^1\times\bbP^1$: an explicit quadric surface]\label{ex:descquadric}
Keep $L=k(\sqrt a)$ and twist $X=\bbP^1\times\bbP^1$ by the same $S_2$-cocycle, so that the
descended variety is $X_E=\Res_{L/k}\bbP^1_L$ with $E=L$, i.e.\ the case $(m,r,n)=(1,2,2)$ of
Proposition \ref{prop:weil}.  Embed $X$ in $\bbP^3$ by Segre, $z_{ij}=u_iv_j$, so that
\[
X\;=\;V\bigl(z_{00}z_{11}-z_{01}z_{10}\bigr)\subseteq\bbP^3_{\ks}.
\]
Exchanging the factors sends $z_{ij}\mapsto z_{ji}$, so on Segre coordinates the twisted action
\eqref{eq:twistedpoly} is $z_{00}\mapsto\tau(z_{00})$, $z_{11}\mapsto\tau(z_{11})$ and
$z_{01}\mapsto\tau(z_{10})$, $z_{10}\mapsto\tau(z_{01})$.  Its invariants are
\[
z_{00}=z_0,\quad z_{11}=z_1,\quad z_{01}=z_2+z_3\sqrt a,\quad z_{10}=z_2-z_3\sqrt a
\qquad(z_0,z_1,z_2,z_3\in k),
\]
so Proposition \ref{prop:descenteq}(iv) turns the Segre equation into
\begin{equation}\label{eq:quadricform}
\Res_{L/k}\bbP^1_L\;\cong\;
\bigl\{\,z_0z_1\;=\;z_2^{2}-a\,z_3^{2}\,\bigr\}\;\subseteq\;\bbP^3_k ,
\end{equation}
a smooth quadric surface over $k$.
\end{example}

\begin{example}[An inner twist: the Severi--Brauer conic]\label{ex:descconic}
Embed $\bbP^1_{\ks}$ in $\bbP^2$ by $\cO(2)$, as the conic $V\bigl(z_0z_2-z_1^{2}\bigr)$, so that
$\Aut(\bbP^1)=\PGL_2$ acts through $\Sym^2$ of the standard representation.  A class
in $H^1(k,\PGL_2)$ is the same thing as a quaternion algebra $A$ over $k$, and the
descended variety is its Severi--Brauer conic: for $A=(a,b)_k$ with
$\mathrm{char}\,k\ne2$,
\[
X_c\;=\;\SB_1(A)\;=\;\bigl\{\,a\,z_0^{2}+b\,z_1^{2}=z_2^{2}\,\bigr\}\subseteq\bbP^2_k
\]
\cite[\S1.3]{GS}, which has a $k$-point --- equivalently is isomorphic to $\bbP^1_k$ --- if and only
if $A$ splits.  
\end{example}

\section{Automorphisms of quiver data}\label{sec:quiverexamples}
The two examples below illustrate \S\ref{rem:autstructure}: the first the three standard families,
in each of which one of the two parts of \eqref{eq:autstructure} is trivial, the second the
smallest quiver in which both are nontrivial.

\begin{example}\label{ex:families}
In each of the following three families 
one of the two parts of $\Aut(Q,d,\theta)$ is nontrivial: the \emph{arrow part}
$\prod_{(v,w)}S_{m_{vw}}$, which permutes parallel arrows, or the \emph{vertex part}
$\Sigma(Q,d,\theta)\subseteq\Sym(V)$, which permutes vertices.  
\begin{enumerate}
\item[(a)] \emph{(The $n$-subspace quiver; pure vertex part.)}  Let $V=\{1,\dots,n,0\}$ with one
arrow $a_i:i\to0$ for each $i$, and
\[
d=(m,\dots,m;r)\ \text{ with }r\ne m,\qquad \theta=(r,\dots,r;-nm),
\]
admissible because $\sum_v\theta_vd_v=n\,rm-nm\,r=0$:
\[
\begin{tikzpicture}[quiv]
  \node[label=above:{$(m)$}] (a1) at (0,1.1)   {$1$};
  \node[label=above:{$(m)$}] (a2) at (1.1,1.1) {$2$};
  \node                      (ad) at (2.2,1.1) {$\cdots$};
  \node[label=above:{$(m)$}] (an) at (3.3,1.1) {$n$};
  \node[label=below:{$(r)$}] (az) at (1.65,0)  {$0$};
  \draw[->] (a1) -- (az);
  \draw[->] (a2) -- (az);
  \draw[->] (an) -- (az);
\end{tikzpicture}
\]
Then
\[
\Rep_{Q,d}=\Mat_{r\times m}^{\oplus n},\quad N=nrm,\qquad
G_{Q,d}=\GL_m^{\times n}\times\GL_r,\quad N'=nm^2+r^2,
\]
with $\Delta=\{(\lambda I_m,\dots,\lambda I_m,\lambda I_r)\}$ and
$(g_1,\dots,g_n,g_0)\cdot(M_i)_i=\bigl(g_0M_ig_i^{-1}\bigr)_i$.  Every $m_{i0}=1$, so the arrow part
is trivial, and the sink cannot be moved, being the only vertex of $d$-value $r\ne m$; hence
\[
\Aut(Q,d,\theta)=\Sigma(Q,d,\theta)=S_n,\qquad
\sA=\Bigl(\bigl(\GL_m^{\times n}\times\GL_r\bigr)\big/\Delta\Bigr)\rtimes S_n ,
\]
the symmetric group permuting the $n$ sources.  This is the group of \S\ref{sec:grass}, and for
$(m,r)=(1,2)$ the group of \cite{FR}.
\item[(b)] \emph{(One vertex with $\ell$ loops; pure arrow part.)}  Let $V=\{\ast\}$ with loops
$a_1,\dots,a_\ell$ and $d=(m)$.  With a single vertex the admissibility condition
$\sum_v\theta_vd_v=0$ reads $\theta_\ast m=0$, and $m\ge1$, so $\theta=0$; the character
$\chi_\theta$ of \eqref{eq:character} is then trivial and every representation is semistable:
\[
\begin{tikzpicture}[quiv]
  \node[label=below:{$(m)$}] (b) at (0,0) {$\ast$};
  \draw[->] (b) to[out=175,in=125,looseness=19]
    node[midway,left,font=\scriptsize]{$a_1$} (b);
  \draw[->] (b) to[out=125,in=75,looseness=19]
    node[midway,above,font=\scriptsize]{$a_2$} (b);
  \draw[->] (b) to[out=55,in=5,looseness=19]
    node[midway,right,font=\scriptsize]{$a_\ell$} (b);
  \node[font=\scriptsize] at (55:0.95) {$\cdots$};
\end{tikzpicture}
\]
Then $\Rep_{Q,d}=\Mat_m(k)^{\oplus\ell}$ of dimension $N=\ell m^2$, $G_{Q,d}=\GL_m$, $\Delta=\Gm$ is
the group of scalars and $\Gbar_{Q,d}=\PGL_m$, acting by simultaneous conjugation
$g\cdot(M_1,\dots,M_\ell)=\bigl(gM_1g^{-1},\dots,gM_\ell g^{-1}\bigr)$; the quotient is the variety
of matrix invariants.  The single vertex cannot be moved, so $\Sigma=1$, while $m_{\ast\ast}=\ell$
makes the arrow part $S_\ell$, permuting the loops; it fixes the vertex and therefore acts trivially
on $G_{Q,d}$, so the semidirect product is direct:
\[
\Aut(Q,d,\theta)=S_\ell,\qquad \sA=\PGL_m\times S_\ell .
\]
The twists are the degree $\ell$ \'etale algebras $F$, with $\Rep_c=\Res_{F/k}\Mat_m(F)$ and
$\Gbar_c=\PGL_m$ --- matrix invariants with coefficients in $F$, which Lemma
\ref{lem:centralising} identifies over $k$ with the split ones.
\item[(c)] \emph{(The generalised Kronecker quiver; pure arrow part.)}  Let $V=\{1,2\}$ with $\ell$
arrows $a_1,\dots,a_\ell:1\to2$, and $d=(d_1,d_2)$, $\theta=(d_2,-d_1)$:
\[
\begin{tikzpicture}[quiv]
  \node[label=below:{$(d_1)$}] (c1) at (0,0)   {$1$};
  \node[label=below:{$(d_2)$}] (c2) at (2.3,0) {$2$};
  \draw[->] (c1) to[bend left=28]  node[midway,above,font=\scriptsize]{$a_1$}      (c2);
  \draw[->] (c1) to[bend right=28] node[midway,below,font=\scriptsize]{$a_\ell$}   (c2);
  \node at (1.15,0) {$\vdots$};
\end{tikzpicture}
\]
Then $\Rep_{Q,d}=\Mat_{d_2\times d_1}^{\oplus\ell}$ of dimension $N=\ell d_1d_2$,
$G_{Q,d}=\GL_{d_1}\times\GL_{d_2}$ of dimension $N'=d_1^2+d_2^2$, and
$(g_1,g_2)\cdot(M_i)_i=\bigl(g_2M_ig_1^{-1}\bigr)_i$.  Exchanging the two vertices would reverse
every arrow, so $\Sigma=1$ even when $d_1=d_2$, and the arrow part is again $S_\ell$:
\[
\Aut(Q,d,\theta)=S_\ell,\qquad \sA=\Gbar_{Q,d}\times S_\ell .
\]
\end{enumerate}
\end{example}

\begin{example}\label{ex:twistgroup}
Let $Q$ have vertex set $V=\{1,2,0\}$ and four arrows
\[
a_1,a_2:1\longrightarrow 0,\qquad b_1,b_2:2\longrightarrow 0,
\]
so that $m_{10}=m_{20}=2$ and all other multiplicities vanish; take
\[
d=(d_1,d_2;d_0)=(m,m;r)\ \text{ with }r\ne m,\qquad
\theta=(\theta_1,\theta_2;\theta_0)=(r,r;-2m),
\]
which is admissible because $\sum_v\theta_vd_v=rm+rm-2mr=0$.  In pictures, with the entry of $d$
at each vertex in brackets:
\[
\begin{tikzpicture}[quiv,every node/.append style={font=\small}]
  \node[label=above:{$(m)$}] (one)  at (-2.2,1.7) {$1$};
  \node[label=above:{$(m)$}] (two)  at ( 2.2,1.7) {$2$};
  \node[label=below:{$(r)$}] (zero) at ( 0,0)     {$0$};
  \draw[->] (one) to[bend left=22]  node[auto,font=\scriptsize]      {$a_1$} (zero);
  \draw[->] (one) to[bend right=22] node[auto,swap,font=\scriptsize] {$a_2$} (zero);
  \draw[->] (two) to[bend right=22] node[auto,swap,font=\scriptsize] {$b_1$} (zero);
  \draw[->] (two) to[bend left=22]  node[auto,font=\scriptsize]      {$b_2$} (zero);
\end{tikzpicture}
\]
Then every object of \S\ref{sub:quivers} is a small explicit group or space:
\[
\Rep_{Q,d}=\Mat_{r\times m}^{\oplus4},\quad N=4rm,\qquad
G_{Q,d}=\GL_m\times\GL_m\times\GL_r,\quad N'=2m^2+r^2,
\]
with $\Delta=\{(\lambda I_m,\lambda I_m,\lambda I_r)\}$ and
$\Gbar_{Q,d}=(\GL_m\times\GL_m\times\GL_r)/\Delta$ of dimension $2m^2+r^2-1$.  For
$M=(M_{a_1},M_{a_2},M_{b_1},M_{b_2})\in\Rep_{Q,d}$ and $(g_1,g_2,g_0)\in G_{Q,d}$, the action
\eqref{eq:repgroup} is
\[
(g_1,g_2,g_0)\cdot M\;=\;\bigl(g_0M_{a_1}g_1^{-1},\;g_0M_{a_2}g_1^{-1},\;
g_0M_{b_1}g_2^{-1},\;g_0M_{b_2}g_2^{-1}\bigr).
\]
The automorphisms are as follows.  The sink $0$ cannot be moved, since $d_0=r\ne m$; the
transposition $\sigma=(1\,2)$ of the two sources, together with $a_i\mapsto b_i$, $b_i\mapsto a_i$,
does preserve $Q$, $d$ and $\theta$; and each pair of parallel arrows may be permuted on its own.
Hence the arrow part is $\prod_{(v,w)}S_{m_{vw}}=S_2\times S_2$, the vertex part is
$\Sigma(Q,d,\theta)=\langle\sigma\rangle\cong S_2$, and $\Aut(Q,d,\theta)$ sits in the split exact
sequence
\begin{equation}\label{eq:autsequenceexample}
1\longrightarrow S_2\times S_2\longrightarrow\Aut(Q,d,\theta)\longrightarrow S_2\longrightarrow1 ,
\end{equation}
so that $\Aut(Q,d,\theta)\cong(S_2\times S_2)\rtimes S_2=S_2\wr S_2\cong D_4$, the dihedral group of
order $8$, acting on the four arrows as the symmetries of the partition
$\bigl\{\{a_1,a_2\},\{b_1,b_2\}\bigr\}$.  The twisting group of Definition \ref{def:twistgroup} is
therefore
\begin{equation}\label{eq:twistgroupexample}
\sA\;=\;\Bigl(\bigl(\GL_m\times\GL_m\times\GL_r\bigr)\big/\Delta\Bigr)\rtimes\bigl(S_2\wr S_2\bigr),
\end{equation}
a group of dimension $2m^2+r^2-1$ with eight connected components; the generator $\sigma$ acts on
$\Rep_{Q,d}$ by $(M_{a_1},M_{a_2},M_{b_1},M_{b_2})\mapsto(M_{b_1},M_{b_2},M_{a_1},M_{a_2})$ and on
$G_{Q,d}$ by $(g_1,g_2,g_0)\mapsto(g_2,g_1,g_0)$, while the arrow part acts on $\Rep_{Q,d}$ alone, by
exchanging $M_{a_1}$ with $M_{a_2}$ or $M_{b_1}$ with $M_{b_2}$.  This is the smallest case in which
\emph{both} parts of \eqref{eq:autstructure} are nontrivial; the three standard families of Example
\ref{ex:families} each have one of the two trivial.
\end{example}

\subsection{Realising an arbitrary finite group}\label{sub:frucht}
The groups occurring in Examples \ref{ex:families} and \ref{ex:twistgroup} are symmetric groups and
wreath products of them, which the arrow part of \eqref{eq:autstructure} forces whenever parallel
arrows are present.

\begin{proposition}\label{prop:frucht}
For every finite group $\Gamma$ there is a quiver datum $(Q,d,\theta)$, with $Q$ simple, bipartite
and acyclic, such that $\Aut(Q,d,\theta)\cong\Gamma$.
\end{proposition}

\begin{proof}
By Frucht's theorem \cite{Fru} there is a finite simple undirected graph $X$, which we may take
without isolated vertices and with at least one edge, such that $\Aut(X)\cong\Gamma$.  Orient it by
subdivision: let $Q$ have vertex set $V(X)\sqcup W$, where $W$ is the edge set of $X$, and for each
edge $e=\{u,v\}$ the two arrows
\[
u\longrightarrow w_e\longleftarrow v .
\]
Distinct arrows into $w_e$ come from distinct vertices, so every $m_{vw}\le1$ and the arrow part of
\eqref{eq:autstructure} is trivial; all arrows run from $V(X)$ to $W$, so $Q$ is bipartite and
acyclic.  A vertex of $V(X)$ has in-degree $0$ and positive out-degree, a vertex of $W$ has
in-degree $2$ and out-degree $0$, so every automorphism of $Q$ preserves the two parts; it is then
determined by its action on $V(X)$, which is an automorphism of $X$, and conversely every
automorphism of $X$ permutes the edges and so lifts.  Hence $\Aut(Q)\cong\Aut(X)\cong\Gamma$.

It remains to choose $d$ and $\theta$ invariant.  Put $d_v=a$ for $v\in V(X)$ and $d_w=b$ for
$w\in W$, with $a,b\ge1$, and $\theta_v=\theta_1$, $\theta_w=\theta_2$ subject to the admissibility
condition
\[
\sum_v\theta_vd_v\;=\;|V(X)|\,a\,\theta_1+|W|\,b\,\theta_2\;=\;0 ,
\]
which has solutions with $\theta_1\ne0$, for instance $\theta_1=|W|b/g$ and
$\theta_2=-|V(X)|a/g$ with $g=\gcd\bigl(|V(X)|a,|W|b\bigr)$.  Both $d$ and $\theta$ are constant on
each of the two parts, hence invariant under $\Aut(Q)$, so that
$\Aut(Q,d,\theta)=\Aut(Q)\cong\Gamma$.
\end{proof}

\end{document}